\documentclass[11pt]{amsart}
\usepackage[T1]{fontenc}
\usepackage{lmodern}
\usepackage[margin=1.2in]{geometry}
\usepackage{amsmath,amssymb,amsthm,mathtools}
\usepackage{microtype}
\usepackage{tikz}

\usepackage[font=small,labelfont=bf,labelsep=space]{caption}
\usepackage[
pagebackref,
colorlinks=true,
linkcolor=blue,
citecolor=blue,
urlcolor=blue]{hyperref}
\usepackage{enumerate,comment}

\numberwithin{equation}{section}

\newtheorem{theorem}{Theorem}[section]
\newtheorem{proposition}[theorem]{Proposition}
\newtheorem{lemma}[theorem]{Lemma}
\newtheorem{corollary}[theorem]{Corollary}
\newtheorem{utheorem}{\textrm{\textbf{Theorem}}}

\theoremstyle{definition}
\newtheorem{problem}[theorem]{Problem}
\newtheorem{example}[theorem]{Example}
\newtheorem{defn}[theorem]{Definition}
\newtheorem{remark}[theorem]{Remark}

\newcommand{\R}{\mathbb{R}}
\newcommand{\C}{\mathbb{C}}
\newcommand{\F}{\mathbb{F}}
\newcommand{\Po}{\mathcal{P}}
\newcommand{\Lob}{\mathcal{L}}
\newcommand{\ip}[2]{[#1,#2]}
\newcommand{\Span}{\operatorname{span}}

\newcommand{\arsinh}{\operatorname{arsinh}}
\newcommand{\diag}{\operatorname{diag}}
\newcommand{\KL}{\operatorname{KL}}
\newcommand{\tr}{\operatorname{tr}}
\newcommand{\dist}{d_{\Lob}}
\newcommand{\Zt}{\mathbb Z/2\mathbb Z}
\newcommand{\doi}[1]{\href{https://doi.org/#1}{\nolinkurl{doi:#1}}}

\title[Hyperbolic distance geometry and statistical comparisons]{Branching and symmetry in hyperbolic distance geometry and statistical comparisons}
\date{\today}

\author[M.~Putinar]{Mihai Putinar}
\address[M.~Putinar]{University of California, Santa Barbara, CA, USA}
\email{mputinar@math.ucsb.edu}

\author[P.K.~Vishwakarma]{Prateek Kumar Vishwakarma}
\address[P.K.~Vishwakarma]{Indian Statistical Institute, New Delhi, India}
\email{\tt prateekv@isid.ac.in, prateekv@alum.iisc.ac.in}



\begin{document}

\begin{abstract}
We identify a discretizable class of hyperbolic distance geometry problems for sparse data on ordered skeletons, where each new vertex attaches to an $n$-clique of earlier vertices in $n$-dimensional Lobachevsky space. One scalar Schur-complement test per insertion decides feasibility from the prescribed distances. With the initial simplex fixed, a branch-and-prune recursion generates all $2^m$ labelled realizations of a feasible skeleton, where $m$ counts the strict tests. Commuting partial reflections generate a group $(\Zt)^m$ that acts freely and transitively on these realizations. Additional distances prune this orbit.

As an application we complete missing Kullback--Leibler comparisons between two-channel real and complex Gaussian covariance models with known entropies. The local test quantity acquires there a statistical meaning: its logarithm is the divergence of a model from the linear covariance structure spanned by its anchors, an outlier score computable from comparisons and entropies alone, and a missing comparison is determined by two such scores, the comparison of the two projections, and one parity bit. Two-point homogeneity reduces every invariant pair statistic to a function of one comparison and two entropies, and identifies the Bhattacharyya affinity with a positive definite radial kernel at the boundary of the Wallach set. In dimension two the test quantity agrees with the Gromov product of a tree metric up to the sharp additive constant $\log 2$.
\end{abstract}

\maketitle

\section{Introduction}

Reconstructing a geometric configuration from selected pairwise distances is a central problem of distance geometry, with applications ranging from molecular conformation to the recovery of relationships encoded by statistical comparisons. Its classical foundations connect distances with algebraic conditions on matrices, as in the work of Cayley and Menger, while positive semidefinite completion theory reveals how the pattern of specified entries governs the passage from local consistency to global realizability \cite{LibertiLavorMaculanMucherino2014,GroneJohnsonSaWolkowicz1984}. In Euclidean molecular geometry, this reconstruction problem led to the Branch-and-Prune method: a suitable ordering reduces successive placements to finitely many choices, and further distances eliminate incompatible branches \cite{LLM,MucherinoLavorLiberti2012}. More recently, hyperbolic representations of hierarchical data, semidefinite methods for hyperbolic distance matrices, and our Lorentz--Gram completion theory have brought related questions into the setting of constant negative curvature \cite{NickelKiela2018,TabaghiDokmanic2020,PV}. These developments motivate an exact reconstruction theory in a prescribed hyperbolic dimension, including a description of all configurations compatible with the available distances. For the ordered sparse patterns studied here, we obtain explicit feasibility tests, a finite construction of every realization, and reflection symmetries that organize the remaining ambiguity and its reduction by additional measurements.

\subsection{An overview of main results}

For integers $N\geq n\geq2$, equip $\R^{n+1}=\R\oplus\R^n$ with the Lorentz bilinear form $\ip{x}{y}=x^tJy$ of signature $(1,n)$, where $J=\diag(1,-I_n)$. The hyperboloid model $\Lob(\R^n)$ of $n$-dimensional hyperbolic space consists of all $x=(x_0,\mathbf{x})$ with $\ip{x}{x}=1$ and $x_0>0$; its geodesic distance is characterized by $\cosh\dist(x,y)=\ip{x}{y}$. A configuration $x_1,\ldots,x_N\in\Lob(\R^n)$ has the Lorentz--Gram matrix
\begin{equation}\label{eq:intro-gram}
K=\bigl(\ip{x_u}{x_v}\bigr)_{u,v=1}^N=\bigl(\cosh\dist(x_u,x_v)\bigr)_{u,v=1}^N .
\end{equation}
A real symmetric matrix is the Lorentz--Gram matrix of a configuration in $\Lob(\R^n)$ if and only if it has diagonal entries $1$, all entries at least $1$, rank at most $n+1$, and exactly one positive eigenvalue \cite[Theorem~A]{PV}. Hyperbolic distance completion asks for the missing entries of a partially specified matrix subject to these constraints, together with the realizing points.

\subsubsection{Ordered realization}

The Euclidean model for our problem is the discretizable molecular distance geometry problem of Liberti, Lavor and Maculan \cite[Section~2.1]{LLM}; more general discretization orders and their symmetries are studied in \cite{MucherinoLavorLibertiDDGP2012,MucherinoLavorLiberti2012}. We develop an exact hyperbolic counterpart in every dimension $n\geq2$. The prescribed distances are encoded by a graph $G=(V,E_0\cup F)$ on $V=\{1,\ldots,N\}$. The ordered skeleton $E_0$ starts with a clique on the first $n$ vertices and attaches each later vertex $i$ to an $n$-clique $S_i$ of earlier vertices, its anchors (Definition~\ref{def:general-skeleton}); $F$ contains any additional prescribed edges. We seek every realization in $\Lob(\R^n)$, up to a common hyperbolic isometry, or a certificate that none exists (Problem~\ref{prob:general-realization}).

\begin{figure}[!t]
\centering
\begin{tikzpicture}[
 x={(3.15cm,0cm)}, y={(0cm,3.45cm)}, z={(3.5cm,0.8cm)},
 font=\fontsize{9}{10.5}\selectfont, line cap=round, line join=round,
 oldedge/.style={draw=black!57,line width=0.7pt},
 faceedge/.style={draw=blue!55!black,line width=1.0pt},
 newedge/.style={draw=teal!70!black,line width=0.95pt},
 % Colour accents for the next attachment, shown only in panel (e).
 nextface/.style={draw=magenta!65!black,line width=1.05pt},
 nextedge/.style={draw=orange!80!black,line width=1.05pt},
 alternative/.style={draw=black!65,line width=0.75pt},
 measure/.style={draw=orange!65!black,line width=1.05pt},
 hidden/.style={dash pattern=on 0pt off 2.2pt,line cap=round},
 vertex/.style={circle,fill=white,draw=black,line width=0.6pt,inner sep=1.65pt},
 newvertex/.style={vertex,fill=teal!70!black},
 nextvertex/.style={vertex,fill=orange!85!black},
 panel/.style={anchor=north west,font=\sffamily\bfseries\small}
]
\def\LegoScale{1.75}
% Store auxiliary coordinates and place the Poincare-model vertex.
\newcommand{\LegoVertex}[4]{%
 \pgfmathsetmacro{\LegoKX}{\LegoScale*(#2)}
 \pgfmathsetmacro{\LegoKY}{\LegoScale*(#3)}
 \pgfmathsetmacro{\LegoKZ}{\LegoScale*(#4)}
 \expandafter\edef\csname LX@#1\endcsname{\LegoKX}
 \expandafter\edef\csname LY@#1\endcsname{\LegoKY}
 \expandafter\edef\csname LZ@#1\endcsname{\LegoKZ}
 \pgfmathsetmacro{\LegoD}{1+sqrt(1-(\LegoKX)^2-(\LegoKY)^2-(\LegoKZ)^2)}
 \coordinate (#1) at
  ({\LegoKX/\LegoD},{\LegoKY/\LegoD},{\LegoKZ/\LegoD});
}
\newcommand{\LegoCoordinates}{%
 \LegoVertex{v1}{-0.32}{ 0.12}{-0.40}
 \LegoVertex{v2}{-0.28}{-0.32}{ 0}
 \LegoVertex{v3}{ 0.30}{-0.24}{ 0}
 \LegoVertex{v4}{-0.08}{ 0.38}{ 0}
 \LegoVertex{vp}{ 0.18}{ 0.08}{ 0.48}
 \LegoVertex{vm}{ 0.18}{ 0.08}{-0.48}
 % New apex across the face {v3,v4,vp} from the previous vertex v2.
 \LegoVertex{v6}{ 0.25}{ 0.33}{ 0.25}
}
% Linear interpolation in the auxiliary Klein coordinates.
\newcommand{\LegoMix}[3]{%
 ((1-\t)*\csname L#1@#2\endcsname+\t*\csname L#1@#3\endcsname)}
% Denominator of the Klein-to-Poincare conversion.
\newcommand{\LegoDen}[2]{%
 (1+sqrt(1-(\LegoMix{X}{#1}{#2})^2
            -(\LegoMix{Y}{#1}{#2})^2
            -(\LegoMix{Z}{#1}{#2})^2))}
% The same analytic geodesic is used for faces, visible ink and dots.
% First argument: empty for a new path, or -- to join face edges.
\newcommand{\LegoCurve}[5]{%
 #1 plot[smooth,samples=31,domain=#4:#5,variable=\t]
 ({(\LegoMix{X}{#2}{#3})/(\LegoDen{#2}{#3})},
  {(\LegoMix{Y}{#2}{#3})/(\LegoDen{#2}{#3})},
  {(\LegoMix{Z}{#2}{#3})/(\LegoDen{#2}{#3})})}
% A curved triangular face: never a straight-sided replacement.
\newcommand{\LegoFill}[4]{%
 \path[fill=#4] \LegoCurve{}{#1}{#2}{0}{1}
  \LegoCurve{--}{#2}{#3}{0}{1}
  \LegoCurve{--}{#3}{#1}{0}{1} --cycle;
}
% Arguments: style (optional), endpoint A, endpoint B, visible intervals.
\newcommand{\LegoEdge}[4][oldedge]{%
 \draw[#1,hidden] \LegoCurve{}{#2}{#3}{0}{1};
 \foreach \LegoFrom/\LegoTo in {#4}{%
  \draw[#1] \LegoCurve{}{#2}{#3}{\LegoFrom}{\LegoTo};
 }
}
\newcommand{\LegoAnchors}{%
 \node[vertex,label=below left:{$x_2$}] at (v2) {};
 \node[vertex,label=below right:{$x_3$}] at (v3) {};
 \node[vertex,label=above:{$x_4$}] at (v4) {};
}
% Fixed page shifts; geometry and label positions otherwise agree.
\begin{scope}[shift={(3.35cm,9.30cm)}]
 \LegoCoordinates
 \node[panel] at (-3.30cm,2.10cm) {(a)};
 % Paint faces first; every edge is drawn afterwards, including hidden ones.
 \LegoFill{v1}{v2}{v4}{black!5}
 \LegoFill{v2}{v3}{v4}{blue!9}
 \LegoEdge[faceedge]{v2}{v3}{0.000000/1.000000}
 \LegoEdge[faceedge]{v2}{v4}{0.000000/1.000000}
 \LegoEdge[faceedge]{v3}{v4}{0.000000/1.000000}
 \LegoEdge[oldedge]{v1}{v2}{0.000000/1.000000}
 \LegoEdge[oldedge]{v1}{v3}{}
 \LegoEdge[oldedge]{v1}{v4}{0.000000/1.000000}
 \LegoAnchors
 \node[vertex,label=left:{$x_1$}] at (v1) {};
\end{scope}
\begin{scope}[shift={(10.55cm,9.30cm)}]
 \LegoCoordinates
 \node[panel] at (-3.30cm,2.10cm) {(b)};
 % Paint faces first; every edge is drawn afterwards, including hidden ones.
 \LegoFill{vm}{v2}{v4}{black!5}
 \LegoFill{vp}{v2}{v4}{teal!8}
 \LegoFill{vp}{v2}{v3}{teal!12}
 \LegoFill{v2}{v3}{v4}{blue!9}
 \LegoEdge[faceedge]{v2}{v3}{0.000000/1.000000}
 \LegoEdge[faceedge]{v2}{v4}{0.000000/1.000000}
 \LegoEdge[faceedge]{v3}{v4}{}
 \LegoEdge[newedge]{vp}{v2}{0.000000/1.000000}
 \LegoEdge[newedge]{vp}{v3}{0.000000/1.000000}
 \LegoEdge[newedge]{vp}{v4}{0.000000/1.000000}
 \LegoEdge[alternative]{vm}{v2}{0.000000/1.000000}
 \LegoEdge[alternative]{vm}{v3}{}
 \LegoEdge[alternative]{vm}{v4}{0.000000/1.000000}
 \LegoAnchors
 \node[newvertex,label=right:{$x_5^+$}] at (vp) {};
 \node[vertex,label=above left:{$x_5^-$}] at (vm) {};
\end{scope}
\begin{scope}[shift={(3.35cm,5.0cm)}]
 \LegoCoordinates
 \node[panel] at (-3.30cm,2.10cm) {(c)};
 % Paint faces first; every edge is drawn afterwards, including hidden ones.
 \LegoFill{v1}{v2}{v4}{black!5}
 \LegoFill{vp}{v2}{v4}{teal!8}
 \LegoFill{vp}{v2}{v3}{teal!12}
 \LegoFill{v2}{v3}{v4}{blue!9}
 \LegoEdge[faceedge]{v2}{v3}{0.000000/1.000000}
 \LegoEdge[faceedge]{v2}{v4}{0.000000/1.000000}
 \LegoEdge[faceedge]{v3}{v4}{}
 \LegoEdge[oldedge]{v1}{v2}{0.000000/1.000000}
 \LegoEdge[oldedge]{v1}{v3}{}
 \LegoEdge[oldedge]{v1}{v4}{0.000000/1.000000}
 \LegoEdge[newedge]{vp}{v2}{0.000000/1.000000}
 \LegoEdge[newedge]{vp}{v3}{0.000000/1.000000}
 \LegoEdge[newedge]{vp}{v4}{0.000000/1.000000}
 \LegoAnchors
 \node[vertex,label=left:{$x_1$}] at (v1) {};
 \node[newvertex,label=right:{$x_5^+$}] at (vp) {};
\end{scope}
\begin{scope}[shift={(10.55cm,5.0cm)}]
 \LegoCoordinates
 \node[panel] at (-3.30cm,2.10cm) {(d)};
 % Paint faces first; every edge is drawn afterwards, including hidden ones.
 \LegoFill{v1}{v2}{v4}{black!5}
 \LegoFill{vp}{v2}{v4}{teal!8}
 \LegoFill{vp}{v2}{v3}{teal!12}
 \LegoFill{v2}{v3}{v4}{blue!9}
 \LegoEdge[faceedge]{v2}{v3}{0.000000/1.000000}
 \LegoEdge[faceedge]{v2}{v4}{0.000000/1.000000}
 \LegoEdge[faceedge]{v3}{v4}{}
 \LegoEdge[oldedge]{v1}{v2}{0.000000/1.000000}
 \LegoEdge[oldedge]{v1}{v3}{}
 \LegoEdge[oldedge]{v1}{v4}{0.000000/1.000000}
 \LegoEdge[newedge]{vp}{v2}{0.000000/1.000000}
 \LegoEdge[newedge]{vp}{v3}{0.000000/1.000000}
 \LegoEdge[newedge]{vp}{v4}{0.000000/1.000000}
 \LegoEdge[alternative]{vm}{v2}{}
 \LegoEdge[alternative]{vm}{v3}{}
 \LegoEdge[alternative]{vm}{v4}{}
 % This additional distance follows its TRUE geodesic, too.
 % It lies inside/behind the assembled tetrahedra, so it is dotted.
 \LegoEdge[measure]{v1}{vp}{}
 % Place the measurement label on the actual curve (t=0.56).
 \begingroup
  \def\t{0.56}
  \node[above=1.5pt,fill=white,inner sep=1pt,text=orange!65!black]
   at ({(\LegoMix{X}{v1}{vp})/(\LegoDen{v1}{vp})},
       {(\LegoMix{Y}{v1}{vp})/(\LegoDen{v1}{vp})},
       {(\LegoMix{Z}{v1}{vp})/(\LegoDen{v1}{vp})}) {$d_{15}$};
 \endgroup
 \LegoAnchors
 \node[vertex,label=left:{$x_1$}] at (v1) {};
 \node[newvertex,label=right:{$x_5^+$}] at (vp) {};
 \node[vertex,label=above left:{$x_5^-$}] at (vm) {};
 \node[anchor=west] at (2.78cm,0.42cm) {$\checkmark$};
 \node[anchor=north] at (-1.37cm,-0.29cm) {$\times$};
\end{scope}
% (e) A second Lego attachment, after choosing/pruning the x_5 branch.
% The upper orange face is bounded by the SAME geodesic routine.
% Paint all faces before any edges so hidden curves remain dotted.
\begin{scope}[shift={(6.95cm,0.70cm)}]
 \LegoCoordinates
 \node[panel] at (-3.30cm,2.10cm) {(e)};
 \LegoFill{v1}{v2}{v4}{black!5}
 \LegoFill{vp}{v2}{v4}{teal!8}
 \LegoFill{vp}{v2}{v3}{teal!12}
 \LegoFill{v2}{v3}{v4}{blue!9}
 % A light orange tint shows the newly attached tetrahedron.
 \LegoFill{v6}{v4}{vp}{orange!16}
 % Highlight the next anchor face; its rear edge is still dotted below.
 \LegoFill{v3}{v4}{vp}{magenta!9}
 \LegoEdge[faceedge]{v2}{v3}{0.000000/1.000000}
 \LegoEdge[faceedge]{v2}{v4}{0.000000/1.000000}
 \LegoEdge[oldedge]{v1}{v2}{0.000000/1.000000}
 \LegoEdge[oldedge]{v1}{v3}{}
 \LegoEdge[oldedge]{v1}{v4}{0.000000/1.000000}
 \LegoEdge[newedge]{vp}{v2}{0.000000/1.000000}
 \LegoEdge[nextface]{v3}{v4}{}
 \LegoEdge[nextface]{vp}{v3}{0.000000/1.000000}
 \LegoEdge[nextface]{vp}{v4}{0.000000/1.000000}
 \LegoEdge[nextedge]{v6}{v3}{}
 \LegoEdge[nextedge]{v6}{v4}{0.000000/1.000000}
 \LegoEdge[nextedge]{v6}{vp}{0.000000/1.000000}
 \LegoAnchors
 \node[vertex,label=left:{$x_1$}] at (v1) {};
 \node[newvertex,label=right:{$x_5^+$}] at (vp) {};
 \node[nextvertex,label=above:{$x_6$}] at (v6) {};
\end{scope}
\end{tikzpicture}
% ======================= END LEGO FIGURE =============================
% END EMBEDDED TIKZ ARTWORK
\caption{Face attachment and pruning in $\Lob(\R^3)$, shown by an oblique projection of the Poincar\'e ball model. All edges follow hyperbolic geodesic arcs; solid portions are visible and dotted portions are hidden by faces. Light shading identifies the shared attachment face even where it lies inside the assembly. (a) The existing tetrahedron $\{x_1,x_2,x_3,x_4\}$ has attachment face $\{x_2,x_3,x_4\}$. (b) The two possible new apexes $x_5^\pm$ are exchanged by reflection in the plane of this face; both candidate tetrahedra are shown together. (c) Choosing $x_5^+$ attaches the next tetrahedron along that face. (d) The additional distance $d_{15}$ retains $x_5^+$ ($\checkmark$) and rejects $x_5^-$ ($\times$). Its labelled, heavier dotted geodesic lies behind the assembly; the rejected candidate is shown as a hidden wireframe. (e) The construction continues by attaching $x_6$ to the face $\{x_3,x_4,x_5^+\}$, outlined in magenta. The three orange geodesics form the new tetrahedron; one of its two possible apex placements is shown. Dotted orange edges remain visible behind its faces. Projected lengths and angles are not hyperbolic measurements.}
\label{fig:lego}
\end{figure}
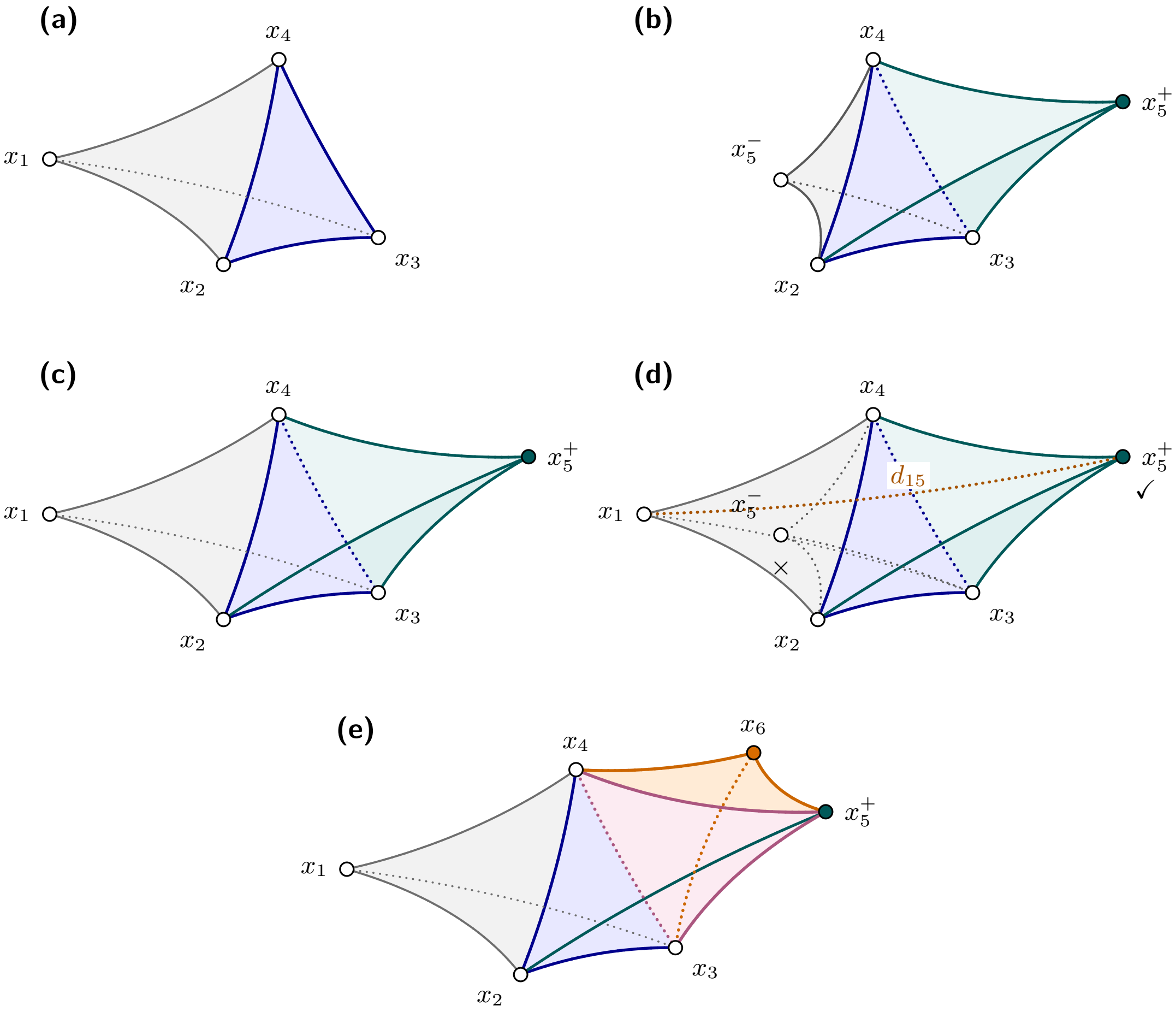

At the insertion of vertex $i$ the prescribed distances determine
\begin{equation}\label{eq:intro-clique-border}
 C_i=\bigl(\cosh d_{uv}\bigr)_{u,v\in S_i},\qquad
 b_i=\bigl(\cosh d_{ui}\bigr)_{u\in S_i},\qquad
 q_i=b_i^tC_i^{-1}b_i,
\end{equation}
where every $C_i$ is assumed to have signature $(1,n-1)$. The scalar $1-q_i$ is the Schur complement of $C_i$ in the bordered matrix of $S_i\cup\{i\}$.
\begin{itemize}
\item \textbf{Theorem~\ref{thm:general-sphere-intersection}} (Sphere intersection and explicit placement). The $n$ hyperbolic spheres about the realized anchors have no common point if $q_i<1$, one if $q_i=1$, and two if $q_i>1$. With $A_i$ the matrix of realized anchors, $\alpha_i=C_i^{-1}b_i$ and $\nu_i$ an explicit Lorentz-unit normal to the anchor span, the candidates are
\begin{equation}\label{eq:intro-factor-extension}
 x_i^\pm=A_i\alpha_i\pm\sqrt{q_i-1}\,\nu_i ,
\end{equation}
exchanged by reflection in the anchor hyperplane $H_i$.

\item \textbf{Theorem~\ref{thm:anchor-distance}} (Geometric meaning of the test). $\cosh\dist(x_i,H_i)=\sqrt{q_i}$, and the nearest point of $H_i$ is $A_i\alpha_i/\sqrt{q_i}$.

\item \textbf{Theorem~\ref{thm:general-existence}} (Global feasibility and exhaustive realization). The skeleton is realizable if and only if $q_i\geq1$ for every $i>n$. With the initial simplex fixed there are then exactly $2^m$ labelled realizations, $m=|\{i>n:q_i>1\}|$, and the additional distances select a subset of them. All $q_i$ and $\alpha_i$ are computed from the data before branching.

\item \textbf{Theorem~\ref{thm:realization-group}} (The realization group). The anchor cliques determine a construction tree. Reflecting the branch rooted at $i$ in the hyperplane $H_i$ defines a partial reflection $g_i$. These are commuting involutions preserving the skeleton distances; they generate a group $\Gamma\cong(\Zt)^{m}$ acting freely and transitively on the fixed-anchor realizations.

\item \textbf{Corollary~\ref{cor:pruned-symmetry} and Proposition~\ref{prop:exact-counts}} (Pruned symmetry and exact counts). A combinatorial condition on $F$ identifies a subgroup $\Gamma_F^+\subseteq\Gamma$, generated by reflections of single branches and of blocks of sibling branches, which acts freely on the surviving realizations; their number is divisible by $|\Gamma_F^+|$. Two surviving realizations have the same completed Lorentz--Gram matrix exactly when they differ by the global reflection in the initial anchor hyperplane, so the number of completed matrices, and of congruence classes, is exactly half the number of surviving realizations.
\end{itemize}
Figure~\ref{fig:lego} illustrates the construction in dimension three, where successive tetrahedra attach along triangular anchor faces.

\subsubsection{Statistical comparisons}

Section~\ref{sec:applications} applies the theory to centered two-channel Gaussian models over $\F=\R$ or $\C$. Writing a covariance as $\Sigma=\rho A$ with $\rho=\sqrt{\det\Sigma}$ and $\det A=1$ identifies
\begin{equation}
 \Po_2(\R)\simeq(0,\infty)\times\Lob(\R^2),\qquad
 \Po_2(\C)\simeq(0,\infty)\times\Lob(\R^3).
\end{equation}
Put $(n,c)=(2,1)$ over $\R$ and $(3,2)$ over $\C$. If the scales $\rho_i$ are known, equivalently the differential entropies, each directed Kullback--Leibler divergence $D_{ij}$ determines the Lorentz--Gram entry $k_{ij}=\cosh\dist(x_i,x_j)$ through
\begin{equation}\label{eq:intro-dictionary}
 D_{ij}=c(r_{ij}k_{ij}-1-\log r_{ij}),\qquad r_{ij}=\rho_i/\rho_j .
\end{equation}
\begin{itemize}
\item \textbf{Theorem~\ref{thm:app-completion}} (Completion of comparisons). Partial comparison data on an ordered skeleton are compatible if and only if $q_i\geq1$ at every insertion; the recursion \eqref{eq:intro-factor-extension} produces every compatible covariance family, and the number of completed comparison arrays is half the number of compatible families.

\item \textbf{Theorem~\ref{thm:app-statistical-consequences}} (Pair statistics). One comparison and two entropies determine the relative covariance spectrum $r_{ij}e^{\pm d_{ij}}$, sharp variance ratios, the Loewner order, all Chernoff and R\'enyi affinities and, at equal entropy, the exact one-observation Bayes error and the Chernoff exponent $c\log\cosh(d_{ij}/2)$.

\item \textbf{Theorem~\ref{thm:app-anchor-geometry}} (Anchor frames, information projection and missing comparisons). In a frame adapted to the anchors, $q_i=(1-\varrho_i^2)^{-1}$ with $\varrho_i$ a correlation coefficient over $\R$, and the two placements are its two signs; over $\C$ they are the two signs of an imaginary cross-covariance. The least Kullback--Leibler divergence from model $i$ to the linear covariance structure spanned by its anchors is $\omega_i=\tfrac c2\log q_i=c\log\cosh h_i$ in either direction. For two models with common anchors the missing entry is
\[
 k_{ij}=\cosh h_i\cosh h_j\cosh\ell_{ij}\mp\sinh h_i\sinh h_j ,
\]
where $\ell_{ij}$ is the distance between the two projections; every value strictly between requires one more hyperbolic dimension, and values outside are impossible.
\end{itemize}

\subsubsection{Invariant kernels and tree-like data}

Section~\ref{sec:harmonic} places these formulas in the harmonic analysis of $\Lob(\R^n)\simeq\mathrm{SO}_0(1,n)/\mathrm{SO}(n)$ \cite{HelgasonGGA2000,Terras2013,Wolf2007}. The Lorentz--Gram kernel is the first nonconstant hyperbolic Gegenbauer kernel \cite{BannaiBlokhuisSeidelDelsarte1984}. The equal-entropy Bhattacharyya affinity $\cosh^{-c}(d/2)$ is a positive definite radial function, with an explicit spherical transform for $n=3$, and its exponent is the first point of the continuous Wallach set of the Lorentz cone (Proposition~\ref{prop:bc-kernel}). Averaging over the compact group fixing the anchors gives the midpoint of the interval of Theorem~\ref{thm:app-anchor-geometry} a meaning (Proposition~\ref{prop:mean-value}).

Section~\ref{sec:trees} shows that in dimension two, when the foot of the perpendicular lies between the anchors,
\[
 (a|b)_x\leq\arsinh\sqrt{q-1}\leq(a|b)_x+\log2,\qquad
 (a|b)_x=\tfrac12(d_{xa}+d_{xb}-d_{ab}),
\]
with $\log 2$ sharp (Proposition~\ref{prop:app-gromov}). These observations concern exact data. The finite realization procedure is exhaustive but may enumerate exponentially many branches; numerical conditioning and inexact comparisons remain questions for further work, for which the Euclidean interval Branch-and-Prune \cite{LavorLibertiMucherino2013} is the natural model.

\subsection*{Organization of the paper} Section~\ref{sec:prelim} recalls the Euclidean antecedent and the Lorentz model. Section~\ref{sec:sphere} proves the local theorems, and Section~\ref{sec:general} the global realization and symmetry results. Sections~\ref{sec:applications}, \ref{sec:harmonic} and~\ref{sec:trees} develop the statistical, harmonic and tree-metric connections.

\section{Preliminaries}\label{sec:prelim}

\subsection{The Euclidean antecedent}\label{sec:euclid}

In the discretizable molecular distance geometry problem \cite{LLM}, the backbone on $V=\{1,\ldots,N\}$ prescribes all distances between vertices at most three positions apart, and the three lengths on every consecutive triple satisfy the strict triangle inequalities. After fixing the first three points, each subsequent point $x_i\in\R^3$ lies on three spheres centred at $x_{i-3},x_{i-2},x_{i-1}$. Three spheres with non-collinear centres meet in at most two points, exchanged by reflection in the plane of the centres. Hence there are at most $2^{N-3}$ realizations with a fixed initial triangle, and Branch-and-Prune explores these choices, rejecting a partial configuration as soon as it violates an additional prescribed distance. In the Lorentz model below each sphere equation is already linear in the ambient coordinates, and the single quadratic equation comes from the hyperboloid itself.

\subsection{Lobachevsky space}

Fix $n\geq2$ and write $\Lob=\Lob(\R^n)=\{x\in\R^{n+1}:\ip{x}{x}=1,\ x_0>0\}$, where $\ip{x}{y}=x_0y_0-\mathbf x\cdot\mathbf y$. We use the conventions of \cite{PV}; compared with \cite{CFKP} the distinguished coordinate is placed first and the sign of the form is reversed. For a linear subspace $W\subseteq\R^{n+1}$, $W^\perp$ denotes its Lorentz-orthogonal complement. The following facts are standard; see \cite{CFKP}, \cite[Chapter~3]{Ratcliffe2019} and \cite[Section~3]{PV}.

\begin{lemma}[Basic facts]\label{lem:general-basics}
\begin{enumerate}[(1)]
    \item For $p\in\Lob$ the tangent space is $T_p\Lob=p^\perp$, the Lorentz form is negative definite on $p^\perp$, and $g_p(v,w)=-\ip{v}{w}$ defines a Riemannian metric of constant curvature $-1$ on $\Lob$ whose distance satisfies $\cosh\dist(x,y)=\ip{x}{y}$. In particular $\ip{x}{y}\geq1$ for $x,y\in\Lob$, with equality only for $x=y$.
    \item If $x\in\R^{n+1}$ satisfies $\ip{x}{x}=1$ and $\ip{x}{a}>0$ for some $a\in\Lob$, then $x\in\Lob$.
    \item A linear map $A$ of $\R^{n+1}$ with $A^tJA=J$ and $A(\Lob)=\Lob$ restricts to an isometry of $\Lob$; every isometry of $\Lob$ is the restriction of a unique such map, and these maps act transitively on $\Lob$.
\end{enumerate}
\end{lemma}

\begin{proof}
For (1) and (3) see the references above. For (2), $x_0\neq0$ because $x_0^2=1+\|\mathbf x\|^2$. If $x_0<0$ then $-x\in\Lob$, so $\ip{-x}{a}\geq1$ by (1), contradicting $\ip{x}{a}>0$.
\end{proof}

\begin{lemma}[Spans of hyperbolic points]
\label{lem:general-span}
Let $a_1,\ldots,a_m\in\Lob$, set $W=\Span\{a_1,\ldots,a_m\}$ and $r=\dim W$. The restriction of the Lorentz form to $W$ is nondegenerate with signature $(1,r-1)$, one has $\R^{n+1}=W\oplus W^\perp$, and the form is negative definite on $W^\perp$. In particular, if $a_1,\ldots,a_n$ are linearly independent, then $W^\perp$ is a negative-definite line and $C=\bigl(\ip{a_j}{a_k}\bigr)_{j,k=1}^{n}$ is invertible with signature $(1,n-1)$, so that $(-1)^{n-1}\det C>0$.
\end{lemma}

\begin{proof}
For $z\in W$ write $z=\ip{z}{a_1}a_1+(z-\ip{z}{a_1}a_1)$. This gives the Lorentz-orthogonal sum $W=\R a_1\oplus(W\cap a_1^\perp)$, positive definite on the first summand and negative definite on the second by Lemma~\ref{lem:general-basics}(1). Nondegeneracy on $W$ gives $W\cap W^\perp=0$ and hence the direct sum; finally $W^\perp\subseteq a_1^\perp$.
\end{proof}

A \emph{hyperbolic hyperplane} is a set $H=\Lob\cap W$ with $W$ an $n$-dimensional subspace of signature $(1,n-1)$. If $\nu\in W^\perp$ with $\ip{\nu}{\nu}=-1$, the map
\begin{equation}\label{eq:general-reflection}
    R_\nu(z)=z+2\ip{z}{\nu}\nu
\end{equation}
fixes $W$ pointwise, sends $\nu$ to $-\nu$, preserves the Lorentz form, and preserves $\Lob$ by Lemma~\ref{lem:general-basics}(2), since $\ip{R_\nu z}{a}=\ip{z}{a}>0$ for $a\in H$. It is the reflection of $\Lob$ in $H$; it does not depend on the sign of $\nu$, and $R_{LW}=LR_WL^{-1}$ for every Lorentz isometry $L$. The \emph{hyperbolic sphere} with centre $a\in\Lob$ and radius $r>0$ is
\[
 S(a,r)=\{x\in\Lob:\dist(x,a)=r\}=\{x\in\Lob:\ip{x}{a}=\cosh r\},
\]
the intersection of $\Lob$ with an affine hyperplane.

\section{Sphere intersection and the anchor hyperplane}\label{sec:sphere}

\begin{utheorem}[Hyperbolic sphere intersection]
\label{thm:general-sphere-intersection}
Let $a_1,\ldots,a_n\in\Lob=\Lob(\R^n)$ be linearly independent, let $W$ be their span, and let $r_1,\ldots,r_n>0$. Put
\[
    A:=(a_1\ \cdots\ a_n)\in\R^{(n+1)\times n},
    \quad
    C:=A^tJA=\bigl(\ip{a_j}{a_k}\bigr)_{j,k=1}^{n},
    \quad
    b:=(\cosh r_1,\ldots,\cosh r_n)^t .
\]
Index the rows of $A$ by $0,\ldots,n$, and let $A_{\widehat{k}}$ be the $n\times n$ matrix obtained by deleting row $k$. Then
\[
    p:=AC^{-1}b,
    \qquad
    \nu:=|\det C|^{-1/2}J\eta,
    \qquad
    \eta:=\bigl((-1)^k\det A_{\widehat{k}}\bigr)_{k=0}^{n},
\]
satisfy $p\in W$ and $\nu\in W^\perp$ with $\ip{\nu}{\nu}=-1$. Setting $q:=b^tC^{-1}b$, we have
\begin{equation}\label{eq:general-candidates}
    \bigcap_{j=1}^{n}S(a_j,r_j)=
    \begin{cases}
        \varnothing, & q<1,\\
        \{p\}, & q=1,\\
        \{p+\sqrt{q-1}\,\nu,\ p-\sqrt{q-1}\,\nu\},
            & q>1.
    \end{cases}
\end{equation}
In the last case the two points are exchanged by the reflection $R_\nu$ in the hyperbolic hyperplane $W\cap\Lob$; in the middle case the unique point lies in that hyperplane.
\end{utheorem}

\begin{proof}
By Lemma~\ref{lem:general-span}, $C$ is invertible with $(-1)^{n-1}\det C>0$ and $W^\perp$ is a negative-definite line.

\emph{The unit normal.} For each column $a_j$ of $A$, expanding the vanishing determinant of $(a_j\ a_1\ \cdots\ a_n)$ along its first column gives $\sum_{k=0}^{n}(a_j)_k(-1)^k\det A_{\widehat{k}}=0$. Thus $A^t\eta=0$, that is, $A^tJ(J\eta)=0$ and $J\eta\in W^\perp$. The Cauchy--Binet formula gives
\[
    \det C=\det(A^tJA)
    =(-1)^n\bigl(\det A_{\widehat{0}}\bigr)^2
      +(-1)^{n-1}\sum_{k=1}^{n}\bigl(\det A_{\widehat{k}}\bigr)^2
    =(-1)^n\eta^tJ\eta ,
\]
so $\eta^tJ\eta=-|\det C|$ and $\ip{\nu}{\nu}=|\det C|^{-1}\eta^tJ\eta=-1$.

\emph{The intersection.} A point $x\in\Lob$ lies on all $n$ spheres if and only if $\ip{a_k}{x}=b_k$ for every $k$. With $\alpha=C^{-1}b$ and $p=A\alpha$ we have $\ip{a_k}{p}=(C\alpha)_k=b_k$ and $\ip{p}{p}=\alpha^tC\alpha=q$. A vector $x\in\R^{n+1}$ solves the same linear equations exactly when $x-p\in W^\perp$, that is, $x=p+t\nu$. Since $\ip{p}{\nu}=0$, the condition $\ip{x}{x}=1$ reads $q-t^2=1$. Every such solution satisfies $\ip{x}{a_1}=\cosh r_1>0$ and therefore lies in $\Lob$ by Lemma~\ref{lem:general-basics}(2). This proves \eqref{eq:general-candidates}. Finally $R_\nu(p+t\nu)=p-t\nu$.
\end{proof}

The quantity $q$ has a metric meaning, used throughout Sections~\ref{sec:applications} and~\ref{sec:trees}.

\begin{utheorem}[Distance to the anchor hyperplane]
\label{thm:anchor-distance}
In the setting of Theorem~\ref{thm:general-sphere-intersection}, assume
$q\geq1$, put $\alpha=C^{-1}b$ and $u=q^{-1/2}p$, and let $x$ be a point
common to the $n$ spheres. Then $u\in W\cap\Lob$, and
\begin{equation}\label{eq:anchor-distance-ineq}
    \ip{x}{y}=\ip{p}{y}\geq\sqrt q
    \qquad\text{for every }y\in W\cap\Lob,
\end{equation}
with equality only for $y=u$. Consequently $u$ is the unique point of
the hyperbolic hyperplane $W\cap\Lob$ nearest to $x$, and the height
$h=\dist(x,W\cap\Lob)$ satisfies
\begin{equation}\label{eq:anchor-distance}
    \cosh h=\sqrt q,
    \qquad
    \sinh h=\sqrt{q-1}.
\end{equation}
Moreover, $u$ is a combination of the anchors $a_1,\ldots,a_n$ with
nonnegative coefficients if and only if $\alpha\geq0$ entrywise.
\end{utheorem}

\begin{proof}
We have $\ip{u}{u}=q^{-1}\ip{p}{p}=1$ and
$\ip{u}{a_1}=q^{-1/2}b_1>0$, so $u\in W\cap\Lob$ by
Lemma~\ref{lem:general-basics}(2). Since $x-p\in W^\perp$, every
$y\in W$ satisfies $\ip{x}{y}=\ip{p}{y}$, and for $y\in W\cap\Lob$,
\[
    \ip{p}{y}=\sqrt q\,\ip{u}{y}=\sqrt q\cosh\dist(u,y)\geq\sqrt q,
\]
with equality only for $y=u$. Because $\cosh$ is increasing on
$[0,\infty)$, $u$ is the unique minimizer of $y\mapsto\dist(x,y)$ on
$W\cap\Lob$, and $\cosh\dist(x,u)=\sqrt q$. Finally
$u=q^{-1/2}\sum_j\alpha_ja_j$, and coefficients in the basis
$a_1,\ldots,a_n$ of $W$ are unique.
\end{proof}

\section{Realization on ordered skeletons}\label{sec:general}

\subsection{Skeletons, data and the problem}

\begin{defn}[Ordered skeleton]
\label{def:general-skeleton}
Let $V=\{1,\ldots,N\}$ with $N\geq n$. Begin with the complete graph on $\{1,\ldots,n\}$, with edge set $E^{(n)}$. For each $i=n+1,\ldots,N$, choose a set $S_i\subseteq\{1,\ldots,i-1\}$ with $|S_i|=n$ which is a clique in $(\{1,\ldots,i-1\},E^{(i-1)})$, and set $E^{(i)}=E^{(i-1)}\cup\bigl\{\{j,i\}:j\in S_i\bigr\}$. We call $(V,E_0)$, $E_0=E^{(N)}$, the \emph{skeleton}, and $S_i$ the \emph{anchor set} of $i$. The initial anchor set is $S_*=\{1,\ldots,n\}$. Let $F$ be any set of additional edges disjoint from $E_0$, and write $G=(V,E_0\cup F)$.
\end{defn}

The consecutive backbone is $S_i=\{i-n,\ldots,i-1\}$. In general, different vertices may use the same anchor clique or attach to different earlier cliques.

\begin{defn}[Distance data and anchor nondegeneracy]
\label{def:general-data}
Assign a positive length $d_{jk}=d_{kj}$ to every edge of $E_0\cup F$, and put $d_{jj}=0$. For a clique $S$ of the skeleton let $C_S=\bigl(\cosh d_{jk}\bigr)_{j,k\in S}$, with $S$ listed in increasing order. The data satisfy the \emph{anchor nondegeneracy condition} if $C_{S_*}$ and every $C_{S_i}$ have signature $(1,n-1)$.
\end{defn}

\begin{problem}[Ordered hyperbolic distance realization]
\label{prob:general-realization}
Given $G$ and data as in Definitions~\ref{def:general-skeleton} and~\ref{def:general-data}, find all maps $i\mapsto x_i\in\Lob(\R^n)$ with $\dist(x_i,x_j)=d_{ij}$ for every $\{i,j\}\in E_0\cup F$, or determine that none exists. Realizations need not be injective. Two realizations are \emph{congruent} if one hyperbolic isometry, possibly a reflection, sends every labelled point of the first to the corresponding point of the second.
\end{problem}

For $i=n+1,\ldots,N$ the data determine
\begin{equation}\label{eq:general-localdata}
    C_i:=C_{S_i},\qquad
    b_i:=\bigl(\cosh d_{si}\bigr)_{s\in S_i},\qquad
    \alpha_i:=C_i^{-1}b_i,\qquad
    q_i:=b_i^tC_i^{-1}b_i .
\end{equation}

\begin{remark}[Dimension three]\label{rem:dim3}
For $n=3$ and the consecutive backbone, the signature condition on $C_i$ says that the anchor triple is non-collinear, which by the hyperbolic law of cosines \cite[Chapter~3]{Ratcliffe2019} is the strict triangle inequality for its three prescribed distances. Problem~\ref{prob:general-realization} is then the exact hyperbolic analogue of the problem of Section~\ref{sec:euclid}: tetrahedra are attached along triangular faces, as in Figure~\ref{fig:lego}.
\end{remark}

\subsection{Existence, finiteness and exhaustive construction}

\begin{proposition}[Existence and congruence of anchor simplices]
\label{prop:general-simplex}
Let $C=\bigl(\cosh d_{jk}\bigr)_{j,k=1}^{n}$ with $d_{jk}=d_{kj}>0$ for $j\neq k$ and $d_{jj}=0$. There exist linearly independent points $a_1,\ldots,a_n\in\Lob(\R^n)$ with $\dist(a_j,a_k)=d_{jk}$ if and only if $C$ has signature $(1,n-1)$. Any two such labelled configurations are congruent.
\end{proposition}

\begin{proof}
Necessity is Lemma~\ref{lem:general-span}. Conversely, write
$C=\left(\begin{smallmatrix}1&c^t\\ c&D\end{smallmatrix}\right)$. By Sylvester's law of inertia the Schur complement $D-cc^t$ is negative definite, so $cc^t-D=BB^t$ with $B\in\R^{(n-1)\times(n-1)}$ invertible. Let $z_2^t,\ldots,z_n^t$ be the rows of $B$ and set $a_1=e_0$, $a_j=(c_j,z_j,0)\in\R\oplus\R^{n-1}\oplus\R$ for $j\geq2$, where $c_j=\cosh d_{1j}$. Then $\ip{a_j}{a_k}=c_jc_k-z_j\cdot z_k=D_{jk}$ for $j,k\geq2$; in particular $\ip{a_j}{a_j}=1$, and $\ip{a_1}{a_j}=c_j$. Thus the $a_j$ lie in $\Lob$, have Lorentz--Gram matrix $C$, and are independent since $C$ is invertible.

Given two such configurations with spans $W,\widetilde W$, the linear map $T:W\to\widetilde W$, $Ta_j=\widetilde a_j$, preserves the Lorentz form. Extend it by sending a Lorentz-unit normal of $W$ to one of $\widetilde W$. The extension $L$ preserves the form, and for $x\in\Lob$ we have $\ip{Lx}{\widetilde a_1}=\ip{x}{a_1}>0$, so $L(\Lob)\subseteq\Lob$ by Lemma~\ref{lem:general-basics}(2); the same holds for $L^{-1}$.
\end{proof}

\begin{utheorem}[Existence on the skeleton and finiteness]
\label{thm:general-existence}
Under the assumptions of Problem~\ref{prob:general-realization}, fix a realization $a_1,\ldots,a_n\in\Lob(\R^n)$ of the initial anchor simplex.
\begin{enumerate}[(1)]
    \item The skeleton data admit a realization in $\Lob(\R^n)$ if and only if $q_i\geq1$ for $i=n+1,\ldots,N$. In this case the skeleton is called \emph{feasible}.
    \item If the skeleton is feasible, the number of labelled skeleton realizations with $x_j=a_j$ for $j\leq n$ is exactly $2^m$, where $m=|\{i>n:q_i>1\}|$.
    \item For arbitrary additional edges $F$, the realizations of $G$ with $x_j=a_j$ for $j\leq n$ form a subset of these, and every congruence class of realizations of $G$ has a representative among them.
\end{enumerate}
\end{utheorem}

\begin{proof}
In any realization of the skeleton the points indexed by $S_i$ have Lorentz--Gram matrix $C_i$; they are linearly independent, because a vanishing combination with coefficient vector $\gamma$ gives $C_i\gamma=0$. Theorem~\ref{thm:general-sphere-intersection} therefore requires $q_i\geq1$. Conversely, start with $x_j=a_j$ and suppose $x_1,\ldots,x_{i-1}$ realize the skeleton on $\{1,\ldots,i-1\}$. Since $S_i$ is a clique there, its realized Lorentz--Gram matrix is $C_i$, whatever choices were made, and Theorem~\ref{thm:general-sphere-intersection} gives one position for $x_i$ if $q_i=1$ and two if $q_i>1$. These satisfy all skeleton edges from $i$ to earlier vertices, which are exactly the edges to $S_i$. The number of extensions depends only on the data, and configurations which differ at a vertex remain distinct, which proves (1) and (2). The edges of $F$ select a subset, and by Proposition~\ref{prop:general-simplex} the initial points of any realization can be moved to $a_1,\ldots,a_n$ by one isometry.
\end{proof}

Algorithmically, the scalars $q_i$ and the vectors $\alpha_i$ are computed once from the data; Branch-and-Prune then places $x_i$ by \eqref{eq:intro-factor-extension} and discards a partial configuration as soon as an edge of $F$ among the placed vertices is violated.

\subsection{Partial reflections and the realization group}

Throughout this subsection the skeleton is feasible and the initial simplex $a_1,\ldots,a_n$ is fixed. Let $\mathcal X_0$ be the set of skeleton realizations with $x_j=a_j$ for $j\leq n$, so that $|\mathcal X_0|=2^m$.

\begin{defn}[Construction tree and branches]
\label{def:construction-tree}
Introduce a root symbol $*$ and set $B_*=\{1,\ldots,n\}$, $B_i=S_i\cup\{i\}$ for $i>n$. Define the parent of $i>n$ by $\pi(i)=*$ if $S_i=S_*$, and $\pi(i)=\max S_i$ otherwise. Since $\pi(i)<i$ whenever $\pi(i)\neq*$, the edges $\{i,\pi(i)\}$ form a rooted tree on $\{*\}\cup\{n+1,\ldots,N\}$, the \emph{construction tree}. The \emph{branch} $D_i$ consists of $i$ and all its descendants.
\end{defn}

\begin{lemma}[Anchor sets and branches]
\label{lem:branch-separation}
\begin{enumerate}[(1)]
    \item For every $i>n$ we have $S_i\subseteq B_{\pi(i)}$.
    \item Every vertex $v>n$ belonging to $S_j$ is a strict ancestor of $j$.
    \item If $j\in D_i$ then $S_j\subseteq S_i\cup D_i$.
    \item Every skeleton edge with exactly one endpoint in $D_i$ has its other endpoint in $S_i$.
\end{enumerate}
\end{lemma}

\begin{proof}
(1) If $\pi(i)=*$ this is the definition. Otherwise $p=\max S_i>n$, and because $S_i$ is a clique, every $v\in S_i\setminus\{p\}$ is an earlier neighbour of $p$. The earlier neighbours of $p$ are exactly $S_p$, so $S_i\subseteq S_p\cup\{p\}$.

(2) Let $v>n$ belong to $S_j$ and $p=\pi(j)$. By (1), $v=p$ or $v\in S_p$; in the latter case repeat the argument at $p$. Parent indices strictly decrease, so the process reaches $v$.

(3) Induct along the path from $i$ to $j$: if $j$ is a child of $p\in D_i$, then $S_j\subseteq S_p\cup\{p\}\subseteq S_i\cup D_i$.

(4) Write the edge as $\{u,v\}$ with $u<v$, so $v>n$ and $u\in S_v$. If $u\in D_i$ then $v\in D_i$ by (2). Hence $v\in D_i$, $u\notin D_i$, and $u\in S_i$ by (3).
\end{proof}

\begin{defn}[Partial reflections]
\label{def:partial-reflections}
For $x\in\mathcal X_0$ and $i>n$ let $W_i(x)=\Span\{x_j:j\in S_i\}$, an $n$-dimensional subspace of signature $(1,n-1)$, and let $R_i^x$ be the reflection \eqref{eq:general-reflection} fixing $W_i(x)$. The \emph{partial reflection} $g_i$ is
\[
    (g_i x)_v=
    \begin{cases}
        R_i^x x_v,&v\in D_i,\\
        x_v,&v\notin D_i.
    \end{cases}
\]
\end{defn}

\begin{utheorem}[Partial reflections and the realization group]
\label{thm:realization-group}
Assume that the skeleton is feasible. Each $g_i$ maps $\mathcal X_0$ onto itself, and the $g_i$ are commuting involutions. The group $\Gamma$ of transformations of $\mathcal X_0$ which they generate is isomorphic to $(\Zt)^{m}$, is generated by the $g_i$ with $q_i>1$, and acts freely and transitively on $\mathcal X_0$. In particular, if every test is strict, then $\Gamma\cong(\Zt)^{N-n}$ with basis $g_{n+1},\ldots,g_N$, and every realization is obtained exactly once as $g_{n+1}^{\varepsilon_{n+1}}\cdots g_N^{\varepsilon_N}x$, $\varepsilon_i\in\{0,1\}$, from any chosen $x\in\mathcal X_0$.
\end{utheorem}

\begin{proof}
\emph{Skeleton distances.} Fix $i>n$ and $x\in\mathcal X_0$. The initial vertices are not in $D_i$. For a skeleton edge, either no endpoint moves, or both are moved by the same isometry $R_i^x$, or exactly one endpoint lies in $D_i$; in that case the other lies in $S_i$ by Lemma~\ref{lem:branch-separation}(4), and its point is fixed by $R_i^x$. Thus $g_ix\in\mathcal X_0$. Every vertex of $S_i$ precedes $i$ while every vertex of $D_i$ is at least $i$, so $W_i(g_ix)=W_i(x)$ and $g_i^2=\mathrm{id}$.

\emph{Commutativity.} Two branches are disjoint or nested. If $D_i\cap D_j=\varnothing$, then $S_i\cap D_j=\varnothing$, since otherwise Lemma~\ref{lem:branch-separation}(2) would make $j$ an ancestor of $i$; similarly $S_j\cap D_i=\varnothing$. Each partial reflection leaves the hyperplane of the other unchanged and they move disjoint sets of vertices, so they commute. If $j$ is a strict descendant of $i$, write $R_i=R_i^x$, $R_j=R_j^x$. By Lemma~\ref{lem:branch-separation}(3) every anchor of $j$ lies in $D_i$ or in $S_i$, hence is mapped by $R_i$ under $g_i$; therefore $W_j(g_ix)=R_iW_j(x)$ and $R_j^{g_ix}=R_iR_jR_i$, while $R_i^{g_jx}=R_i$. For $v\in D_j$,
\[
    (g_jg_i x)_v=(R_iR_jR_i)(R_i x_v)=R_iR_jx_v=(g_ig_jx)_v ,
\]
for $v\in D_i\setminus D_j$ both compositions give $R_ix_v$, and outside $D_i$ nothing moves.

\emph{Structure.} Let $I\subseteq\{i>n:q_i>1\}$ be nonempty and $i=\min I$. For $j\in I\setminus\{i\}$ all vertices of $D_j$ exceed $i$, so $g_j$ does not move the point at $i$, whereas $g_i$ exchanges the two positions of $x_i$, which are distinct because $q_i>1$. Hence $\prod_{j\in I}g_j$ has no fixed point in $\mathcal X_0$. The subgroup $\Gamma_{>}$ generated by the $g_i$ with $q_i>1$ is therefore isomorphic to $(\Zt)^m$ and acts freely; since $|\mathcal X_0|=2^m$ it acts transitively. Finally let $g\in\Gamma$ and $x\in\mathcal X_0$, and choose $h\in\Gamma_{>}$ with $hx=gx$. Every $y\in\mathcal X_0$ is $h'x$ with $h'\in\Gamma_{>}$, and $gy=h'gx=h'hx=hy$ because $\Gamma$ is abelian. Thus $g=h$ and $\Gamma=\Gamma_{>}$.
\end{proof}

A generator $g_i$ with $q_i=1$ need not be trivial: the point $x_i$ lies in its anchor hyperplane, but its descendants need not, and $g_i$ then coincides with a product of generators with strict tests.

\subsection{Symmetries surviving the additional edges}

The additional edges $F$ destroy some of the partial reflections. Those which survive are identified by a combinatorial condition. Single generators are not the only survivors: vertices attached to the \emph{same} anchor clique are reflected in the same hyperplane, and may survive only jointly.

\begin{defn}[Admissible sibling blocks]\label{def:admissible}
For an anchor clique $S$ put $\mathrm{Ch}(S)=\{i>n:S_i=S\}$. The elements of $\mathrm{Ch}(S)$ have the same parent, so their branches are pairwise disjoint. For nonempty $I\subseteq\mathrm{Ch}(S)$ put
\[
 D_I=\bigcup_{i\in I}D_i,\qquad g_I=\prod_{i\in I}g_i .
\]
We call $I$ \emph{$F$-admissible} if every edge of $F$ with exactly one endpoint in $D_I$ has its other endpoint in $S$. Let $\Gamma_F^+\subseteq\Gamma$ be the subgroup generated by all $g_I$ with $I$ admissible, let $I_F$ be the set of $i>n$ such that $\{i\}$ is admissible, and $\Gamma_F=\langle g_i:i\in I_F\rangle\subseteq\Gamma_F^+$.
\end{defn}

\begin{corollary}[Divisibility of the number of realizations]
\label{cor:pruned-symmetry}
Assume that the skeleton is feasible, and let
$\mathcal X_F\subseteq\mathcal X_0$ be the set of realizations of
$G=(V,E_0\cup F)$ with $x_j=a_j$ for $j\leq n$. Then $\Gamma_F^+$ maps
$\mathcal X_F$ onto itself and acts freely on it. Consequently
$|\mathcal X_F|$ is divisible by $|\Gamma_F^+|$. If every test is
strict, then $|\Gamma_F^+|=2^{r_F}$, where $r_F$ is the rank over
$\Zt$ of the indicator vectors of the admissible blocks, and
$r_F\geq|I_F|$.
\end{corollary}

\begin{proof}
Let $I\subseteq\mathrm{Ch}(S)$ be admissible and $x\in\mathcal X_F$. The vertices of $S$ precede every $i\in I$, so no $g_i$, $i\in I$, moves an anchor in $S$, and all of them reflect in the same hyperplane $W_S(x)=\Span\{x_s:s\in S\}$. Hence $g_I$ applies one reflection $R_S^x$ to the points indexed by $D_I$ and fixes the others. For an edge of $F$, either no endpoint moves, or both are moved by $R_S^x$, or exactly one endpoint lies in $D_I$ and the other lies in $S$, whose point is fixed by $R_S^x$. Thus $g_Ix\in\mathcal X_F$, and $g_I$ is an involution. Freeness is inherited from $\Gamma$ (Theorem~\ref{thm:realization-group}), so $\mathcal X_F$ is a disjoint union of orbits of cardinality $|\Gamma_F^+|$. If every test is strict, $\Gamma$ is a vector space over $\Zt$ with basis $(g_i)_{i>n}$, in which $g_I$ has the indicator vector of $I$.
\end{proof}

The global reflection is always admissible. The children of the root are exactly $\mathrm{Ch}(S_*)$, their branches partition $\{n+1,\ldots,N\}$, and every edge leaving $D_{\mathrm{Ch}(S_*)}=\{n+1,\ldots,N\}$ ends in $S_*$. Thus
\begin{equation}\label{eq:gstar}
 g_*:=g_{\mathrm{Ch}(S_*)}\in\Gamma_F^+\qquad\text{for every }F,
\end{equation}
and $g_*$ reflects the whole configuration in the initial anchor hyperplane $H_*=\Lob\cap\Span\{a_1,\ldots,a_n\}$.

\begin{proposition}[Completions and congruence classes]
\label{prop:exact-counts}
Assume that the skeleton is feasible and $N>n$.
\begin{enumerate}[(1)]
\item Either every realization in $\mathcal X_0$ lies entirely in $H_*$, and then $g_*=\mathrm{id}$, or none does, and then $g_*$ has no fixed point. The second case occurs whenever $q_i>1$ for some $i$ with $S_i=S_*$, in particular if $q_{n+1}>1$.
\item If $g_*\neq\mathrm{id}$, then for $x,y\in\mathcal X_F$ the following are equivalent: $x$ and $y$ have the same Lorentz--Gram matrix; $x$ and $y$ are congruent; $y\in\{x,g_*x\}$. Consequently the number of completions of the partial Lorentz--Gram matrix in $\Lob(\R^n)$, and the number of congruence classes of realizations of $G$, both equal
\[
 \tfrac12|\mathcal X_F|\leq2^{m-1}.
\]
\item If $g_*=\mathrm{id}$, both numbers equal $|\mathcal X_F|$.
\end{enumerate}
\end{proposition}

\begin{proof}
(1) The transformation $g_*$ applies the reflection $R_*$ in $H_*$ to every $x_v$, $v>n$, and fixes the anchors, so $g_*x=x$ exactly when $x$ lies in $H_*$. Since $\Gamma$ acts freely, an element with one fixed point is the identity. If $S_i=S_*$ and $q_i>1$, then $x_i\notin H_*$.

(2) If $y=g_*x$, then $y_v=R_*x_v$ for all $v$, so the two are congruent, and congruent configurations have the same Lorentz--Gram matrix. Conversely suppose that $x,y$ have the same Lorentz--Gram matrix. Since some point of $x$ lies outside $\Span\{a_1,\ldots,a_n\}$, the points of $x$ span $\R^{n+1}$; choose a basis $x_{v_0},\ldots,x_{v_n}$ among them. The vectors $y_{v_0},\ldots,y_{v_n}$ have the same invertible Gram matrix and form a basis as well. The linear map $L$ with $Lx_{v_k}=y_{v_k}$ preserves the Lorentz form, and for every $v$ the vector $Lx_v-y_v$ is Lorentz-orthogonal to the basis $(y_{v_k})$, so $Lx_v=y_v$. As $L$ fixes $a_1,\ldots,a_n$, it fixes their span pointwise and preserves its orthogonal line; hence $L=I$ or $L=R_*$, that is, $y=x$ or $y=g_*x$. By Theorem~\ref{thm:general-existence}(3) every congruence class of realizations, and by \cite[Theorem~A]{PV} every completion, is represented in $\mathcal X_F$, which gives the counts; the bound follows from $|\mathcal X_F|\leq2^m$.

(3) If all points lie in $\Span\{a_1,\ldots,a_n\}$, the argument of (2) applied inside this span gives $L=I$.
\end{proof}

\begin{remark}[Algorithmic use and the Euclidean counterpart]
\label{rem:pruned-symmetry}
For the consecutive skeleton every anchor clique has a single child, so $\Gamma_F^+=\Gamma_F$; moreover $D_i=\{i,\ldots,N\}$, and $i\in I_F$ if and only if no edge $\{u,v\}\in F$ satisfies $u<i-n$ and $v\geq i$. This is the hyperbolic form of the symmetry criterion known for the Euclidean discretizable molecular problem \cite{MucherinoLavorLiberti2012}, where the number of realizations is, for generic data, exactly the corresponding power of two \cite{LibertiMassonLeeLavorMucherino2014}. For general skeletons the single generators do not suffice: if two children $i,j$ of the same clique are joined by an edge of $F$, neither $\{i\}$ nor $\{j\}$ is admissible, but $\{i,j\}$ may be, and then $g_ig_j$ survives (see Example~\ref{ex:four-models}). Whether $|\mathcal X_F|=|\Gamma_F^+|$ for generic feasible hyperbolic data with $\mathcal X_F\neq\varnothing$ is left open. Computationally, Corollary~\ref{cor:pruned-symmetry} allows the search to keep one representative per admissible block; the full set $\mathcal X_F$ is recovered by applying $\Gamma_F^+$, as in the Euclidean symmetry-driven variants of Branch-and-Prune \cite{FidalgoEtAl2018}.
\end{remark}

\section{Statistical comparisons}
\label{sec:applications}

Do selected comparisons between statistical models determine comparisons that were never observed? We study this question for two-channel covariance models over $\R$ and $\C$, whose Kullback--Leibler divergences convert exactly into Lorentz--Gram entries in dimensions two and three. Gaussian divergences are used to compare and aggregate covariance models \cite{Nielsen2024Jeffreys}; pairwise dissimilarity tables enter exemplar selection and clustering \cite{YenMalioutovKumar2016}; and complex covariance comparisons have an established role in polarimetric radar analysis \cite{FreryNascimentoCintra2014,ConradsenNielsenSkriver2016}. The setting below is that of comparisons and entropies reported without the underlying covariance matrices.

\subsection{The dictionary}

Let $\F$ be $\R$ or $\C$, let $\Po_2(\F)$ be the positive definite real symmetric or Hermitian $2\times2$ matrices, and let $B^*$ denote the transpose over $\R$ and the conjugate transpose over $\C$. The centered Gaussian models have densities
\[
 p_\Sigma(z)=
 \begin{cases}
 (2\pi\sqrt{\det\Sigma})^{-1}
       \exp(-\tfrac12z^*\Sigma^{-1}z),&z\in\R^2,\\[2pt]
 (\pi^2\det\Sigma)^{-1}
       \exp(-z^*\Sigma^{-1}z),&z\in\C^2,
 \end{cases}
\]
the second being the proper complex Gaussian with $\operatorname E(ZZ^*)=\Sigma$ and $\operatorname E(ZZ^t)=0$ \cite{Goodman1963}. For models $P_{\Sigma_1},\ldots,P_{\Sigma_N}$ we write
\[
 D_{ij}=\KL(P_{\Sigma_i}\Vert P_{\Sigma_j})
       =\int_{\F^2}p_{\Sigma_i}\log\frac{p_{\Sigma_i}}{p_{\Sigma_j}},
 \qquad
 \rho_i=\sqrt{\det\Sigma_i},\qquad r_{ij}=\frac{\rho_i}{\rho_j},
\]
for the directed Kullback--Leibler divergences \cite{KullbackLeibler1951} and the scales, and we use the constants
\begin{equation}\label{eq:app-field-constants}
 (n,c)=\begin{cases}(2,1),&\F=\R,\\ (3,2),&\F=\C.
 \end{cases}
\end{equation}
The differential entropy $h(P)=-\int p\log p$ satisfies
\begin{equation}\label{eq:app-entropy-scale}
 h(P_{\Sigma_i})=a_{\F}+c\log\rho_i,\qquad
 a_{\R}=\log(2\pi e),\quad a_{\C}=2\log(\pi e),
\end{equation}
so known entropies are the same as known scales. They leave unknown the shapes $\rho_i^{-1}\Sigma_i$ of determinant one. A common mean can be translated to zero; different means are outside this reduction (see Remark~\ref{rem:other-families}).

\begin{proposition}[Covariance shapes, comparisons and Lorentz--Gram entries]
\label{prop:app-dictionary}
\begin{enumerate}[(1)]
\item The real-linear maps
\begin{equation}\label{eq:app-covariance-map}
 A_{\R}(x)=
 \begin{pmatrix}x_0+x_1&x_2\\x_2&x_0-x_1\end{pmatrix},
 \qquad
 A_{\C}(x)=
 \begin{pmatrix}x_0+x_1&x_2+\mathrm i x_3\\
                 x_2-\mathrm i x_3&x_0-x_1\end{pmatrix}
\end{equation}
are bijections of $\R^{n+1}$ onto the symmetric, respectively Hermitian, $2\times2$ matrices, with $\det A_\F(x)=\ip{x}{x}$ and $\tr A_\F(x)=2x_0$. They restrict to bijections of $\Lob(\R^n)$ onto the matrices of determinant one in $\Po_2(\F)$, and
\begin{equation}\label{eq:app-trace-lorentz}
 \tfrac12\tr\bigl(A_{\F}(y)^{-1}A_{\F}(x)\bigr)=\ip{x}{y}\qquad(x,y\in\Lob(\R^n)).
\end{equation}
Thus every $\Sigma\in\Po_2(\F)$ is uniquely $\rho A_\F(x)$ with $\rho>0$ and $x\in\Lob(\R^n)$.
\item For $\Sigma_i=\rho_iA_\F(x_i)$ and $k_{ij}=\ip{x_i}{x_j}=\cosh\dist(x_i,x_j)$,
\begin{equation}\label{eq:app-divergence-from-gram}
 D_{ij}=\frac c2\Bigl\{\tr(\Sigma_j^{-1}\Sigma_i)-2+\log\frac{\det\Sigma_j}{\det\Sigma_i}\Bigr\}
       =c\bigl(r_{ij}k_{ij}-1-\log r_{ij}\bigr).
\end{equation}
For fixed scales this is invertible,
\begin{equation}\label{eq:app-gram-from-divergence}
 k_{ij}=r_{ij}^{-1}\bigl(D_{ij}/c+1+\log r_{ij}\bigr),
\end{equation}
so either directed comparison determines the symmetric entry $k_{ij}$ and the reverse comparison $D_{ji}=c\bigl(r_{ij}^{-1}k_{ij}-1+\log r_{ij}\bigr)$. With $R=\diag(\rho_1,\ldots,\rho_N)$, $\ell=(\log\rho_i)_i$ and the all-one column $\mathbf1$,
\begin{equation}\label{eq:app-matrix-transformation}
 K=R^{-1}\bigl(D/c+\mathbf1\mathbf1^t+\ell\mathbf1^t-\mathbf1\ell^t\bigr)R,
 \qquad
 D=c\bigl(RKR^{-1}-\mathbf1\mathbf1^t-\ell\mathbf1^t+\mathbf1\ell^t\bigr).
\end{equation}
If all scales are equal, $D=c(K-\mathbf1\mathbf1^t)$ is symmetric.
\item A full array $D$ with zero diagonal arises from covariances $\Sigma_i\in\Po_2(\F)$ with $\det\Sigma_i=\rho_i^2$ if and only if the matrix $K$ of \eqref{eq:app-matrix-transformation} is symmetric, has all entries at least $1$, has exactly one positive eigenvalue, and has rank at most $n+1$.
\end{enumerate}
\end{proposition}

\begin{proof}
(1) Put $z=x_2$ or $z=x_2+\mathrm ix_3$. The determinant is $x_0^2-x_1^2-|z|^2$ and the trace is $2x_0$; a Hermitian $2\times2$ matrix is positive definite exactly when both are positive. The inverse coordinates of $\left(\begin{smallmatrix}a&z\\\overline z&b\end{smallmatrix}\right)$ are $x_0=(a+b)/2$, $x_1=(a-b)/2$, $x_2+\mathrm ix_3=z$. For $y\in\Lob(\R^n)$ with off-diagonal entry $w$, $A_\F(y)^{-1}=\left(\begin{smallmatrix}y_0-y_1&-w\\-\overline w&y_0+y_1\end{smallmatrix}\right)$, and the trace of its product with $A_\F(x)$ is $2(x_0y_0-x_1y_1-\operatorname{Re}(w\overline z))=2\ip{x}{y}$.

(2) The normalizing constants give
$\log(p_{\Sigma_i}/p_{\Sigma_j})(z)=\frac c2\{\log(\det\Sigma_j/\det\Sigma_i)+z^*(\Sigma_j^{-1}-\Sigma_i^{-1})z\}$, and $\operatorname E_i(Z^*BZ)=\tr(B\Sigma_i)$. This is the first equality. Then $\tr(\Sigma_j^{-1}\Sigma_i)=2r_{ij}k_{ij}$ by \eqref{eq:app-trace-lorentz} and $\det\Sigma_j/\det\Sigma_i=r_{ij}^{-2}$. The remaining formulas are rearrangements; note $(RKR^{-1})_{ij}=r_{ij}k_{ij}$ and $(\ell\mathbf1^t-\mathbf1\ell^t)_{ij}=\log r_{ij}$.

(3) By (1) and (2) covariance families with the prescribed scales correspond to configurations in $\Lob(\R^n)$, and their comparison arrays to Lorentz--Gram matrices; apply \cite[Theorem~A]{PV}.
\end{proof}

The real hyperboloid description in (1) appears in \cite[Section~3.3]{Moakher2005}; for the geometry of positive definite matrices see also \cite{BhatiaHolbrook2006,Lin2019,KhareVishwakarma2025}. The dictionary is compatible with the natural symmetries, and this is the source of all pair formulas below.

\begin{proposition}[Changes of channels and the normal form of a pair]
\label{prop:app-pair-normal-form}
With the notation above, the following assertions hold.
\begin{enumerate}[(1)]
\item For $B\in\F^{2\times2}$ with $|\det B|=1$, the congruence $\Sigma\mapsto B\Sigma B^*$, induced by the change of observations $Z\mapsto BZ$, preserves every scale and every comparison $D_{ij}$. The map $L_B=A_\F^{-1}\circ(B\,\cdot\,B^*)\circ A_\F$ is a linear isometry of the Lorentz form which preserves $\Lob(\R^n)$, and $B\rho A_\F(x)B^*=\rho A_\F(L_Bx)$.
\item For any pair $\Sigma_i,\Sigma_j$, with $d_{ij}=\dist(x_i,x_j)$, there is such a $B$ with
\[
 B\Sigma_jB^*=\rho_jI_2,\qquad B\Sigma_iB^*=\rho_i\diag(e^{d_{ij}},e^{-d_{ij}}).
\]
Consequently every pair statistic which is invariant under invertible linear changes of the observation, such as an $f$-divergence, a R\'enyi divergence, an affinity or a Bayes error, is a function of $(r_{ij},d_{ij})$ alone, hence of one directed comparison and the two entropies.
\item Over $\C$, a proper Gaussian vector with real covariance $\Delta$ is $X+\mathrm iY$ with $X,Y$ independent real centered Gaussian vectors of covariance $\Delta/2$. Hence every invariant statistic of a complex pair equals the same statistic for two independent observations of the real pair with the same $(r_{ij},d_{ij})$.
\end{enumerate}
\end{proposition}

\begin{proof}
(1) Trace of $\Sigma_j^{-1}\Sigma_i$ and determinant ratios are invariant under congruence, and $\det(B\Sigma B^*)=\det\Sigma$. Since $\det A_\F(w)=\ip{w}{w}$, the real-linear map $L_B$ preserves the quadratic form $\ip{w}{w}$, hence the bilinear form by polarization; it preserves positive definiteness, hence $\Lob(\R^n)$.

(2) The matrix $H=\Sigma_j^{-1/2}\Sigma_i\Sigma_j^{-1/2}=r_{ij}A_j^{-1/2}A_iA_j^{-1/2}$, where $A_v=A_\F(x_v)$, has determinant $r_{ij}^2$ and trace $2r_{ij}\cosh d_{ij}$ by \eqref{eq:app-trace-lorentz}, so its eigenvalues are $r_{ij}e^{\pm d_{ij}}$. Choose $U$ orthogonal or unitary with $U^*HU=r_{ij}\diag(e^{d_{ij}},e^{-d_{ij}})$ and put $B=\rho_j^{1/2}U^*\Sigma_j^{-1/2}$; then $|\det B|=1$. A common rescaling of both covariances is also a linear change of the observation, so an invariant statistic does not depend on $\rho_j$.

(3) If $\operatorname E(ZZ^*)=\Delta$ is real and $\operatorname E(ZZ^t)=0$, then $\operatorname E(XX^t)=\operatorname E(YY^t)=\Delta/2$ and $\operatorname E(XY^t)=0$. Apply this in the frame of (2).
\end{proof}

\begin{remark}[Fisher--Rao geometry]\label{rem:fisher}
On the family of centered Gaussian covariances the Fisher information metric is $g_\Sigma=\frac c2\tr\bigl((\Sigma^{-1}d\Sigma)^2\bigr)$. Writing $\Sigma=\rho A_\F(x)$ gives $\Sigma^{-1}d\Sigma=d\log\rho\,I+A^{-1}dA$ with $\tr(A^{-1}dA)=0$, and therefore
\[
 g_\Sigma=c\bigl((d\log\rho)^2+ds_{\Lob}^2\bigr).
\]
Models of equal entropy are at Fisher--Rao distance $\sqrt c\,\dist(x,y)$; compare \cite{Moakher2005,BhatiaHolbrook2006}. The hyperbolic configuration is thus the configuration of the models in their own information geometry, and the product structure is what allows the entropies to be prescribed independently of the shapes.
\end{remark}

\subsection{Completion of covariance comparisons}
\label{subsec:app-completion}

\begin{problem}[Completion of covariance comparisons]
\label{prob:app-gaussian}
Given the field $\F$, scales $\rho_1,\ldots,\rho_N>0$, and selected directed values $D_{ij}$, determine all full comparison arrays arising from $\Sigma_i\in\Po_2(\F)$ with $\det\Sigma_i=\rho_i^2$, or establish incompatibility.
\end{problem}

A pair $\{i,j\}$ is \emph{specified} if $D_{ij}$ or $D_{ji}$ is given; its entry $k_{ij}$ is defined by \eqref{eq:app-gram-from-divergence}, and if both directions are given they must define the same $k_{ij}$. Each specified comparison must satisfy
\begin{equation}\label{eq:app-comparison-lower-bound}
 D_{ij}\geq c\bigl(r_{ij}-1-\log r_{ij}\bigr),
\end{equation}
which is $k_{ij}\geq1$; equality means that $\Sigma_i$ and $\Sigma_j$ are proportional. The specified pairs form the comparison graph, and the problem is the completion of the partial matrix $K$ in $\Lob(\R^n)$.

\begin{utheorem}[Completion of covariance comparisons]
\label{thm:app-completion}
Let $N\geq n$, and suppose that the comparison graph is $G=(V,E_0\cup F)$ with an ordered skeleton as in Definition~\ref{def:general-skeleton}, that the directions are consistent and \eqref{eq:app-comparison-lower-bound} holds on every specified pair, and that the matrices
\[
 C_{\mathrm{init}}=(k_{uv})_{u,v=1}^{n},\qquad
 C_i=(k_{uv})_{u,v\in S_i}\quad(i>n)
\]
have signature $(1,n-1)$. Put $b_i=(k_{ui})_{u\in S_i}$, $\alpha_i=C_i^{-1}b_i$ and $q_i=b_i^t\alpha_i$; these are functions of the prescribed comparisons and entropies. Fix covariances $\Sigma_1,\ldots,\Sigma_n$ realizing the initial clique.
\begin{enumerate}[(1)]
\item Covariance families compatible with the skeleton comparisons exist if and only if $q_i\geq1$ for every $i>n$. Exactly $2^m$ of them extend the fixed initial covariances, $m=|\{i>n:q_i>1\}|$, and they form one orbit of the group $\Gamma\cong(\Zt)^m$ of Theorem~\ref{thm:realization-group}.
\item The families compatible with all specified comparisons form a subset $\mathcal C$ of these, produced exhaustively by the recursion \eqref{eq:intro-factor-extension} with the comparisons in $F$ used for pruning; $|\mathcal C|$ is divisible by $|\Gamma_F^+|$.
\item Each family in $\mathcal C$ determines a completed array by \eqref{eq:app-matrix-transformation}. If $q_i>1$ for some $i$ with $S_i=S_*$, two families give the same completed array exactly when they are exchanged by the global reflection $g_*$, so there are exactly $\tfrac12|\mathcal C|\leq2^{m-1}$ completed comparison arrays.
\end{enumerate}
\end{utheorem}

\begin{proof}
By Proposition~\ref{prop:app-dictionary} families with the prescribed scales correspond bijectively to configurations in $\Lob(\R^n)$, and compatibility with a comparison is compatibility with its Lorentz--Gram entry. The initial clique is realizable by Proposition~\ref{prop:general-simplex}, and fixing it loses no completed array. The assertions are then Theorems~\ref{thm:general-existence} and~\ref{thm:realization-group}, Corollary~\ref{cor:pruned-symmetry} and Proposition~\ref{prop:exact-counts}.
\end{proof}

\begin{remark}[What the hypotheses mean statistically]
\label{rem:app-hypotheses}
All hypotheses are conditions on the reported comparisons and entropies. Over $\R$ an anchor set is a pair of models whose covariances are not proportional; over $\C$ it is a triple of models whose covariances are linearly independent over $\R$. A value $q_i<1$ certifies that the local data are inconsistent with the two-channel Gaussian model; identifying which reported entry is erroneous requires redundancy assumptions on $F$ which we do not analyse.
\end{remark}

\begin{example}[Four real models, I]
\label{ex:four-models}
Let $\F=\R$ and consider four models of equal entropy, $\rho_1=\cdots=\rho_4=1$, so that $D=K-\mathbf1\mathbf1^t$. Suppose that
\[
 D_{12}=\tfrac14,\qquad D_{13}=D_{23}=\tfrac12,\qquad
 D_{14}=2,\qquad D_{24}=\tfrac54
\]
are known and $D_{34}$ is missing. The comparison graph is an ordered skeleton with $S_3=S_4=\{1,2\}$ and $F=\varnothing$, and
\[
 C=\begin{pmatrix}1&\tfrac54\\[2pt]\tfrac54&1\end{pmatrix},\quad
 b_3=\begin{pmatrix}\tfrac32\\[2pt]\tfrac32\end{pmatrix},\quad
 b_4=\begin{pmatrix}3\\[2pt]\tfrac94\end{pmatrix},\quad
 \alpha_3=\begin{pmatrix}\tfrac23\\[2pt]\tfrac23\end{pmatrix},\quad
 \alpha_4=\begin{pmatrix}-\tfrac13\\[2pt]\tfrac83\end{pmatrix},\quad
 q_3=2,\quad q_4=5 .
\]
Both tests are strict, so with the anchors $\Sigma_1=I$, $\Sigma_2=\diag(2,\tfrac12)$ fixed there are four compatible families,
\[
 \Sigma_3=\begin{pmatrix}2&\sigma\\ \sigma&1\end{pmatrix},\qquad
 \Sigma_4=\begin{pmatrix}5&2\sigma'\\2\sigma'&1\end{pmatrix},
 \qquad\sigma,\sigma'\in\{1,-1\},
\]
with $k_{34}=\tfrac72-2\sigma\sigma'$. They give two completed arrays,
\[
 D_{34}=\tfrac12\ \ (\sigma=\sigma')\qquad\text{or}\qquad D_{34}=\tfrac92\ \ (\sigma\neq\sigma'),
\]
each shared by the two families exchanged by $g_*=g_3g_4$, in agreement with Theorem~\ref{thm:app-completion}(3). If $D_{34}$ is then reported, $F=\{\{3,4\}\}$: neither $\{3\}$ nor $\{4\}$ is admissible, but $\{3,4\}$ is, $\Gamma_F^+=\{1,g_3g_4\}$, and $|\mathcal C|=2=|\Gamma_F^+|$.
\end{example}

\subsection{What one comparison determines}
\label{subsec:app-spectra}

An observation is a vector $Z=(Z_1,Z_2)^t$ with two channels, and for $w\in\F^2$ the scalar observation $w^*Z$ has variance $w^*\Sigma w$. For two models, deciding from one observation which of them generated it, with equal prior probabilities, has the smallest probability of error
\[
 P_e(i,j)=\tfrac12\int_{\F^2}\min\bigl(p_{\Sigma_i},p_{\Sigma_j}\bigr),
\]
attained by choosing the model with the larger density. For $0<\alpha<1$ the Chernoff coefficient, with the Bhattacharyya coefficient as the case $\alpha=\tfrac12$, is
\[
 \mathrm C_\alpha(i,j)=\int_{\F^2}p_{\Sigma_i}^{\alpha}p_{\Sigma_j}^{1-\alpha},
 \qquad \mathrm{BC}_{ij}=\mathrm C_{1/2}(i,j),
\]
and the R\'enyi divergence of order $\alpha$ is $(\alpha-1)^{-1}\log\mathrm C_\alpha(i,j)$.

\begin{utheorem}[Pair statistics from one comparison and two entropies]
\label{thm:app-statistical-consequences}
Let $\Sigma_i=\rho_iA_\F(x_i)$, $\Sigma_j=\rho_jA_\F(x_j)$ in $\Po_2(\F)$, and write $r=r_{ij}$, $d=d_{ij}=\dist(x_i,x_j)$, $k=\cosh d$.
\begin{enumerate}[(1)]
\item \emph{(Relative spectrum and variance ratios.)}
The eigenvalues of $\Sigma_j^{-1}\Sigma_i$ are $re^{\pm d}=r\bigl(k\pm\sqrt{k^2-1}\bigr)$, and for every nonzero $w\in\F^2$,
\begin{equation}\label{eq:app-variance-bounds}
 re^{-d}\leq\frac{w^*\Sigma_iw}{w^*\Sigma_jw}\leq re^{d},
\end{equation}
with both bounds attained. In particular $d$ is the Thompson distance between the two shapes $A_v=\rho_v^{-1}\Sigma_v$: $d=\log\max_{w\neq0}\bigl(w^*A_iw/w^*A_jw\bigr)$.

\item \emph{(Loewner order.)}
$\Sigma_i\preccurlyeq\Sigma_j$ if and only if $d\leq\log(\rho_j/\rho_i)$, equivalently $\rho_i\leq\rho_j$ and $D_{ij}\leq c\bigl(\tfrac12(r^2-1)-\log r\bigr)$. Distinct models of equal entropy are never comparable.

\item \emph{(Affinities.)}
For $0<\alpha<1$,
\begin{equation}\label{eq:app-chernoff}
 \mathrm C_\alpha(i,j)=r^{c(\frac12-\alpha)}
   \Bigl(\frac{\alpha^2}{r}+(1-\alpha)^2r+2\alpha(1-\alpha)k\Bigr)^{-c/2},
 \qquad
 \mathrm{BC}_{ij}=\Bigl(\frac{r+r^{-1}+2k}{4}\Bigr)^{-c/2}.
\end{equation}
If $\rho_i=\rho_j$, then $\mathrm{BC}_{ij}=\cosh^{-c}(d/2)$ and the Chernoff information is
\begin{equation}\label{eq:app-chernoff-information}
 \max_{0<\alpha<1}\bigl(-\log\mathrm C_\alpha(i,j)\bigr)=c\log\cosh\frac d2 ,
\end{equation}
attained at $\alpha=\tfrac12$.

\item \emph{(Discrimination.)}
In general
$\tfrac12\bigl(1-\sqrt{1-\mathrm{BC}_{ij}^2}\bigr)\leq P_e(i,j)\leq\tfrac12\mathrm{BC}_{ij}$.
If $\rho_i=\rho_j$, then $D_{ij}=D_{ji}=c(\cosh d-1)$ and
\begin{equation}\label{eq:app-error}
 P_e(i,j)=
 \begin{cases}
 \displaystyle
 \frac12-\frac1\pi\arctan\!\Bigl(\sinh\frac{d}2\Bigr)
 =\frac12-\frac1\pi\arctan\sqrt{\frac{D_{ij}}2},
 &\F=\R,\\[10pt]
 \displaystyle
 \frac1{1+e^{d}}
 =\frac12\biggl(1-\sqrt{\frac{D_{ij}}{D_{ij}+4}}\biggr),
 &\F=\C,
 \end{cases}
\end{equation}
a strictly decreasing function of $d$.
\end{enumerate}
\end{utheorem}

\begin{proof}
(1) The spectrum was found in the proof of Proposition~\ref{prop:app-pair-normal-form}(2). With $H=\Sigma_j^{-1/2}\Sigma_i\Sigma_j^{-1/2}$ and $v=\Sigma_j^{1/2}w$ the quotient is the Rayleigh quotient $v^*Hv/v^*v$.

(2) By (1), $\Sigma_i\preccurlyeq\Sigma_j$ means $re^{d}\leq1$. Since $d\geq0$ this is $r\leq1$ and $k\leq\cosh\log r=\tfrac12(r+r^{-1})$, which is the stated bound by \eqref{eq:app-divergence-from-gram}. If $r=1$ it forces $d=0$.

(3) For centered Gaussian densities on $\F^2$,
$\int p_{\Sigma_i}^{\alpha}p_{\Sigma_j}^{1-\alpha}
=\bigl[(\det\Sigma_i)^{\alpha}(\det\Sigma_j)^{1-\alpha}
\det(\alpha\Sigma_i^{-1}+(1-\alpha)\Sigma_j^{-1})\bigr]^{-c/2}$. This is invariant, so we may use the normal form of Proposition~\ref{prop:app-pair-normal-form}(2) with $\rho_j=1$: then $\det\Sigma_i=r^2$ and
\[
 \det\bigl(\alpha\Sigma_i^{-1}+(1-\alpha)I\bigr)
 =\frac{\alpha^2}{r^2}+(1-\alpha)^2+\frac{2\alpha(1-\alpha)k}{r},
\]
which gives \eqref{eq:app-chernoff}. For $r=1$, $-\log\mathrm C_\alpha=\frac c2\log\bigl(1+2\alpha(1-\alpha)(k-1)\bigr)$ is maximal at $\alpha=\frac12$, with value $\frac c2\log\frac{1+k}2=c\log\cosh\frac d2$.

(4) The two bounds are those of \cite{Kailath1967}. Let $\rho_i=\rho_j$; if $d=0$ the models coincide and $P_e=\tfrac12$. Let $d>0$, $\lambda=e^d$, and use the normal form with unit scales: under model $j$ the observation $Y$ has covariance $I$, under model $i$ covariance $\diag(\lambda,\lambda^{-1})$, with laws $Q_j,Q_i$ and densities $f_j,f_i$. Then
$\log(f_i/f_j)=\frac c2(\lambda-1)\bigl(\lambda^{-1}|y_1|^2-|y_2|^2\bigr)$, so
\begin{equation}\label{eq:decision-region}
 \mathcal R:=\{f_i>f_j\}=\{|y_2|^2<\lambda^{-1}|y_1|^2\},
 \qquad
 P_e(i,j)=\tfrac12\bigl(1-Q_i(\mathcal R)+Q_j(\mathcal R)\bigr).
\end{equation}
Over $\R$, a standard normal vector $W$ has uniformly distributed direction, so $\Pr(|W_2|<t|W_1|)=\frac2\pi\arctan t$ (two opposite sectors of opening $2\arctan t$; see Figure~\ref{fig:app-real-error-geometry}). Under $Q_j$, $Y\sim W$; under $Q_i$, $Y\sim(\lambda^{1/2}W_1,\lambda^{-1/2}W_2)$ and $\mathcal R$ becomes $|W_2|<\lambda^{1/2}|W_1|$. With $\varphi=\arctan e^{-d/2}$ and $\psi=\arctan e^{d/2}$ we get $P_e=\frac12-\frac{\psi-\varphi}\pi$, and $\tan(\psi-\varphi)=\frac12(e^{d/2}-e^{-d/2})=\sinh\frac d2$. Here $D_{ij}=\cosh d-1=2\sinh^2\frac d2$.

Over $\C$, the coordinates of a proper Gaussian vector with covariance $\diag(s_1,s_2)$ are independent and $|Y_k|^2$ is exponential with mean $s_k$. For independent exponentials $E_1,E_2$ of mean one, $\Pr(E_2<tE_1)=\frac t{1+t}$. Hence $Q_j(\mathcal R)=\Pr(E_2<\lambda^{-1}E_1)=\frac1{1+\lambda}$, $Q_i(\mathcal R)=\Pr(E_2<\lambda E_1)=\frac\lambda{1+\lambda}$, and $P_e=\frac1{1+\lambda}$. Here $D_{ij}=2(\cosh d-1)$ and $\tanh^2\frac d2=\frac{D_{ij}}{D_{ij}+4}$.
\end{proof}

\begin{figure}[!htbp]
\centering
\resizebox{\linewidth}{!}{%
\begingroup
\definecolor{errorJ}{RGB}{30,91,130}
\definecolor{errorI}{RGB}{156,73,28}
\definecolor{angleInk}{RGB}{83,65,109}
\begin{tikzpicture}[
  >=stealth, font=\small, line cap=round, line join=round,
  panel/.style={anchor=west,font=\small\bfseries,inner sep=0pt},
  axis/.style={->,draw=black!60,line width=.4pt},
  boundary/.style={draw=black!80,dash pattern=on 2.6pt off 2pt,line width=.55pt},
  circle contour/.style={draw=errorJ,line width=.85pt},
  ellipse contour/.style={draw=errorI,line width=.85pt,
                         dash pattern=on 4pt off 1.6pt on .8pt off 1.6pt},
  key text/.style={anchor=west,inner sep=0pt},
  point name/.style={inner sep=1.3pt},
  angle mark/.style={line width=.55pt}
]
  \pgfmathsetmacro{\slopeA}{0.5}
  \pgfmathsetmacro{\slopeB}{1/\slopeA}
  \pgfmathsetmacro{\phiDeg}{atan(\slopeA)}
  \pgfmathsetmacro{\psiDeg}{90-\phiDeg}
  \pgfmathsetmacro{\thetaDeg}{\psiDeg-\phiDeg}

  \node at (6.52,.66)
    {$a=e^{-d/2},\quad b=e^{d/2}=a^{-1},\quad
      \varphi=\arctan a,\quad \psi=\arctan b,\quad \theta=\psi-\varphi$};

  % (a) The decision region in the observation plane.
  \node[panel] at (0,0) {(a) The decision region};
  \begin{scope}[shift={(3.00,-2.32)}]
    \def\X{2.42}
    \pgfmathsetmacro{\edgeY}{\slopeA*\X}
    \foreach \side in {-1,1}
      \fill[errorJ!10] (0,0)--({\side*\X},\edgeY)
         --({\side*\X},-\edgeY)--cycle;

    \draw[axis] (-2.57,0)--(2.70,0) node[right,black] {$y_1$};
    \draw[axis] (0,-1.69)--(0,1.75) node[above,black] {$y_2$};
    \draw[boundary] (-\X,-\edgeY)--(\X,\edgeY)
      node[pos=.89,sloped,above,inner sep=1.4pt] {$y_2=a y_1$};
    \draw[boundary] (-\X,\edgeY)--(\X,-\edgeY)
      node[pos=.11,sloped,above,inner sep=1.4pt] {$y_2=-a y_1$};

    \draw[circle contour] (0,0) circle[radius=1];
    \draw[ellipse contour] (0,0) ellipse[x radius=\slopeB,y radius=\slopeA];
    \foreach \ang in {\phiDeg,-\phiDeg,180-\phiDeg,180+\phiDeg}
      \fill[black!85] ({\ang}:1) circle[radius=1pt];

    \node at (1.94,-.61) {$\mathcal R$};
    \node at (.63,1.20) {$\mathcal R^c$};
  \end{scope}

  \draw[circle contour] (.28,-4.55)--(.80,-4.55);
  \node[key text] at (.98,-4.55)
    {$Q_j$ contour \quad $y_1^2+y_2^2=1$};
  \draw[ellipse contour] (.28,-5.05)--(.80,-5.05);
  \node[key text] at (.98,-5.05)
    {$Q_i$ contour \quad $(y_1/b)^2+(y_2/a)^2=1$};
  \node[key text] at (.28,-5.61)
    {$Q_j=\operatorname{Law}(W),\quad Q_i=\operatorname{Law}(bW_1,aW_2)$.};

  % (b) The two errors in standard-normal coordinates.
  \node[panel] at (6.94,0) {(b) Error sectors in standard coordinates};
  \begin{scope}[shift={(9.97,-2.32)}]
    \def\rad{1.65}
    \foreach \direction/\col in {0/errorJ,180/errorJ,90/errorI,270/errorI}{
      \pgfmathsetmacro{\firstRay}{\direction-\phiDeg}
      \pgfmathsetmacro{\lastRay}{\direction+\phiDeg}
      \fill[\col!20] (0,0)--(\firstRay:\rad)
        arc[start angle=\firstRay,end angle=\lastRay,radius=\rad]--cycle;
      \draw[\col!85!black,line width=.52pt]
        (\firstRay:\rad)--(0,0)--(\lastRay:\rad);
    }

    \draw[black!40,line width=.4pt,densely dotted] (0,0) circle[radius=.93];
    \draw[black!50,line width=.45pt] (0,0) circle[radius=\rad];
    \foreach \direction/\col in {0/errorJ,180/errorJ,90/errorI,270/errorI}{
      \pgfmathsetmacro{\firstRay}{\direction-\phiDeg}
      \pgfmathsetmacro{\lastRay}{\direction+\phiDeg}
      \draw[\col,line width=1.25pt] (\firstRay:\rad)
        arc[start angle=\firstRay,end angle=\lastRay,radius=\rad];
    }

    \draw[axis] (-1.94,0)--(1.96,0) node[right,black] {$w_1$};
    \draw[axis] (0,-1.82)--(0,1.86) node[above,black] {$w_2$};

    \draw[angle mark,errorJ] (0:.70)
      arc[start angle=0,end angle=\phiDeg,radius=.70];
    \draw[angle mark,angleInk] (\phiDeg:.70)
      arc[start angle=\phiDeg,end angle=\psiDeg,radius=.70];
    \draw[angle mark,errorI] (\psiDeg:.70)
      arc[start angle=\psiDeg,end angle=90,radius=.70];
    \node[text=errorJ] at ({.5*\phiDeg}:1.20) {$\varphi$};
    \node[text=angleInk] at (45:1.18) {$\theta$};
    \node[text=errorI] at ({90-.5*\phiDeg}:1.19) {$\varphi$};

    \draw[angle mark,black!70] (0:.53)
      arc[start angle=0,end angle=-\psiDeg,radius=.53];
    \node at (-44:.78) {$\psi$};
    \draw[->,black!64,line width=.55pt] (180:1.87)
      arc[start angle=180,end angle=270,radius=1.87];
    \node[anchor=east,font=\scriptsize] at (215:1.91) {quarter-turn};
  \end{scope}

  \filldraw[draw=errorJ,fill=errorJ!20] (7.19,-4.63) rectangle (7.64,-4.48);
  \node[key text] at (7.85,-4.55)
    {Error under $j$ when $|W_2|<a|W_1|$};
  \filldraw[draw=errorI,fill=errorI!20] (7.19,-5.13) rectangle (7.64,-4.98);
  \node[key text] at (7.85,-5.05)
    {Error under $i$ when $|W_2|\ge b|W_1|$};
  \node[key text] at (7.19,-5.61)
    {For $W\sim N(0,I_2)$ the angle is uniform.};

  \node at (6.52,-6.36)
    {$\displaystyle
      Q_j(\mathcal R)=Q_i(\mathcal R^c)
        =\frac{4\varphi}{2\pi},\qquad
      P_e(i,j)=\frac{2\varphi}{\pi}
        =\frac12\left(1-\frac{4\theta}{2\pi}\right)
        =\frac12-\frac{\theta}{\pi}.$};

\end{tikzpicture}
\endgroup%
}
\caption[Equal-prior Gaussian discrimination in the plane]{%
Equal-prior discrimination between two centered real two-channel Gaussian
models of equal entropy, illustrated for $\lambda=e^{d_{ij}}=4$.
\textup{(a)} The circle and ellipse are contours of $f_j$ and $f_i$ at the
same density level; the dashed lines bound the shaded region
$\mathcal R=\{f_i>f_j\}$ of \eqref{eq:decision-region}, where the rule
selects $i$. \textup{(b)} In standard-normal coordinates the errors under
$j$ and $i$ occupy the horizontal and vertical sectors, each pair
subtending $4\varphi$, so that $P_e(i,j)=2\varphi/\pi=\frac12-\theta/\pi$
with $\tan\theta=\sinh(d_{ij}/2)$.}
\label{fig:app-real-error-geometry}
\end{figure}

\begin{remark}[Consequences and complements]
\label{rem:app-pair}
\begin{enumerate}[(1)]
\item \emph{Bounds valid for every completion.} Under the hypotheses of Theorem~\ref{thm:app-completion}, let $k_{ij}^{\max}$ be the largest value of a missing entry $k_{ij}$ over the finite set $\mathcal C$. Since the upper bound in \eqref{eq:app-variance-bounds} increases with $k$, the constant $r_{ij}\bigl(k_{ij}^{\max}+\sqrt{(k_{ij}^{\max})^2-1}\bigr)$ bounds the variance ratio for every compatible family and every $w$, and it is attained.
 
\item \emph{Many observations.} By Chernoff's theorem \cite{Chernoff1952}, the optimal error in discriminating two models from $m$ independent observations is $\exp(-m\,\xi+o(m))$, where $\xi$ is the Chernoff information. By \eqref{eq:app-chernoff-information}, at equal entropy $\xi=c\log\cosh(d_{ij}/2)$: the asymptotic counterpart of \eqref{eq:app-error} is again an explicit increasing function of the hyperbolic distance.
\item \emph{The two fields.} By Proposition~\ref{prop:app-pair-normal-form}(3), the constant $c=2$ counts real observations: $D$, $\log\mathrm C_\alpha$ and the Chernoff information of a complex pair are twice those of the real pair with the same $(r,d)$, and the complex error in \eqref{eq:app-error} is the two-observation error of the real pair. We also note that for equal scales over $\R$ the lower bound in (4) equals $1/(1+e^{d})$, the exact complex error at the same distance.
 
\end{enumerate}
\end{remark}

\begin{example}[Four real models, II]
\label{ex:four-models-2}
In Example~\ref{ex:four-models} the two completions $k_{34}\in\{\tfrac32,\tfrac{11}2\}$ answer natural questions differently. The best constant $\kappa$ in $w^t\Sigma_3w\leq\kappa\,w^t\Sigma_4w$ is $k_{34}+\sqrt{k_{34}^2-1}$, that is,
\[
 \kappa=\tfrac12\bigl(3+\sqrt5\bigr)\approx2.62
 \quad\text{or}\quad
 \kappa=\tfrac12\bigl(11+3\sqrt{13}\bigr)\approx10.91 ;
\]
without further information only the second is guaranteed. The least error in deciding between models $3$ and $4$ from one observation is
\[
 \tfrac12-\tfrac1\pi\arctan\tfrac12\approx0.352
 \quad\text{or}\quad
 \tfrac12-\tfrac1\pi\arctan\tfrac32\approx0.187 ,
\]
and the Chernoff exponents are $\tfrac12\log\tfrac54\approx0.112$ or $\tfrac12\log\tfrac{13}4\approx0.589$. Any determination of $D_{34}$ with an error smaller than $2$ settles all three questions.
\end{example}

\subsection{Anchor geometry and its statistical interpretation}
\label{subsec:app-common-anchor}

For an insertion $i$ with anchor clique $S_i$, the scalar $q_i$ enters in three ways: it decides the placement relative to the anchors (Theorem~\ref{thm:general-sphere-intersection}); through the height $\cosh h_i=\sqrt{q_i}$ (Theorem~\ref{thm:anchor-distance}) it measures the fit of model $i$ to the covariance structure of its anchors; and for two models with common anchors it bounds the missing comparison. An \emph{anchor frame} is a change of observations $Z\mapsto BZ$, $|\det B|=1$, simplifying the anchor covariances; by Proposition~\ref{prop:app-pair-normal-form}(1) it changes no comparison and no entropy. An \emph{information projection} of $P_{\Sigma_v}$ onto a family of Gaussian laws is a member of the family minimizing $\KL(P_{\Sigma_v}\Vert P_\Sigma)$ or, in the reverse direction, $\KL(P_\Sigma\Vert P_{\Sigma_v})$.

\par\addvspace{2pt}
\noindent\begin{minipage}{\linewidth}
\centering
\captionsetup{skip=4pt}
\begin{tikzpicture}[
 yscale=.70,
 x={(12.4cm,-2.4cm)},y={(3.8cm,5.2cm)},z={(0.2cm,8.8cm)},
 line cap=round,line join=round,font=\small,
 rim/.style={draw=blue!28!black!45,line width=.55pt},
 face/.style={draw=blue!55!black,line width=1.05pt},
 previous/.style={draw=black!40,line width=.8pt},
 attachment/.style={draw=teal!69!black,line width=.95pt},
 candidate/.style={draw=teal!60!black,densely dotted,line width=1.05pt},
 normal/.style={draw=violet!68!black,line width=1.1pt},
 test edge/.style={draw=orange!74!black,line width=1.5pt},
 test alternate/.style={test edge,dash pattern=on 3.6pt off 2.5pt},
 point/.style={circle,draw=black!78,fill=white,inner sep=1.75pt,
   line width=.7pt},
 foot/.style={point,draw=violet!68!black,inner sep=1.4pt},
 math label/.style={fill=white,fill opacity=.91,text opacity=1,inner sep=1.6pt}
]
 \newcommand{\LegoStatVertex}[4]{%
  \pgfmathsetmacro{\StatX}{1.75*(#2)}
  \pgfmathsetmacro{\StatY}{1.75*(#3)}
  \pgfmathsetmacro{\StatZ}{1.75*(#4)}
  \expandafter\edef\csname StatX@#1\endcsname{\StatX}
  \expandafter\edef\csname StatY@#1\endcsname{\StatY}
  \expandafter\edef\csname StatZ@#1\endcsname{\StatZ}
  \pgfmathsetmacro{\StatD}{1+sqrt(1-(\StatX)^2-(\StatY)^2-(\StatZ)^2)}
  \coordinate (#1) at ({\StatX/\StatD},{\StatY/\StatD},{\StatZ/\StatD});
 }
 \LegoStatVertex{v1}{-.32}{.12}{-.40}
 \LegoStatVertex{v2}{-.28}{-.32}{0}
 \LegoStatVertex{v3}{.30}{-.24}{0}
 \LegoStatVertex{v4}{-.08}{.38}{0}
 \LegoStatVertex{vp}{.18}{.08}{.48}
 \LegoStatVertex{vm}{.18}{.08}{-.48}
 \LegoStatVertex{u1}{-.32}{.12}{0}
 \LegoStatVertex{u5}{.18}{.08}{0}
 % A patch of the entire anchor plane extends beyond the anchor triangle.
 \LegoStatVertex{ha}{-.43}{.09}{0}
 \LegoStatVertex{hb}{-.30}{-.40}{0}
 \LegoStatVertex{hc}{.31}{-.37}{0}
 \LegoStatVertex{hd}{.45}{-.13}{0}
 \LegoStatVertex{he}{.25}{.35}{0}
 \LegoStatVertex{hf}{-.10}{.46}{0}
 \newcommand{\StatMix}[3]{%
  ((1-\t)*\csname Stat#1@#2\endcsname+\t*\csname Stat#1@#3\endcsname)}
 \newcommand{\StatDen}[2]{%
  (1+sqrt(1-\StatMix{X}{#1}{#2}^2-\StatMix{Y}{#1}{#2}^2
            -\StatMix{Z}{#1}{#2}^2))}
 % Klein chords map to true Poincare geodesics. Faces use the same curves.
 \newcommand{\StatArc}[3]{%
  #1 plot[smooth,samples=25,domain=0:1,variable=\t]
   ({\StatMix{X}{#2}{#3}/\StatDen{#2}{#3}},
    {\StatMix{Y}{#2}{#3}/\StatDen{#2}{#3}},
    {\StatMix{Z}{#2}{#3}/\StatDen{#2}{#3}})}
 \newcommand{\StatFace}[4]{%
  \path[fill=#4,fill opacity=.8]
    \StatArc{}{#1}{#2}\StatArc{--}{#2}{#3}\StatArc{--}{#3}{#1} -- cycle;
 }
 \path[fill=blue!4,draw,rim]
  \StatArc{}{ha}{hb}\StatArc{--}{hb}{hc}\StatArc{--}{hc}{hd}
  \StatArc{--}{hd}{he}\StatArc{--}{he}{hf}\StatArc{--}{hf}{ha} -- cycle;
 \StatFace{v1}{v2}{v4}{black!8}
 \StatFace{vp}{v2}{v4}{teal!11}
 \StatFace{vp}{v3}{v4}{teal!15}
 \StatFace{v2}{v3}{v4}{blue!12}

 \foreach \A/\B in {v2/v3,v3/v4,v4/v2} {\draw[face] \StatArc{}{\A}{\B};}
 \foreach \A in {v2,v3,v4} {
  \draw[previous] \StatArc{}{v1}{\A};
  \draw[attachment] \StatArc{}{vp}{\A};
  \draw[candidate] \StatArc{}{vm}{\A};
 }
 \foreach \A/\B in {v1/u1,u5/vp,u5/vm} {
  \draw[white,line width=2.7pt] \StatArc{}{\A}{\B};
  \draw[normal] \StatArc{}{\A}{\B};
 }
 \draw[white,line width=3.3pt] \StatArc{}{v1}{vm};
 \draw[white,line width=3.3pt] \StatArc{}{v1}{vp};
 \draw[test alternate] \StatArc{}{v1}{vm};
 \draw[test edge] \StatArc{}{v1}{vp};

 \node[point,fill=black!65,label=below left:$x_1$] at (v1) {};
 \node[point,label=left:$x_2$] at (v2) {};
 \node[point,label=right:$x_3$] at (v3) {};
 \node[point] at (v4) {};
 \node[math label,anchor=south east,inner sep=1pt] at ([xshift=-2pt,yshift=2pt]v4) {$x_4$};
 \node[point,draw=teal!69!black,fill=teal!69!black,label=right:$x_5^+$] at (vp) {};
 \node[point,draw=teal!69!black,label=right:$x_5^-$] at (vm) {};
 \node[foot] at (u1) {};
 \node[foot] at (u5) {};
 % Label positions below are in page coordinates.
 \node[math label,anchor=west] at (-3.30cm,1.39cm) {$u_1$};
 \node[math label,anchor=west] at (2.45cm,-.08cm) {$u_5$};
 \node[math label,text=violet!68!black] at (-3.89cm,.26cm) {$h_1$};
 \node[math label,text=violet!68!black] at (2.13cm,2.20cm) {$h_5$};
 \node[math label,text=violet!68!black] at (2.15cm,-1.69cm) {$h_5$};
 \node[math label,text=orange!74!black] at (-.35cm,1.12cm) {$d_{15}^{+}$};
 \node[math label,text=orange!74!black] at (-.32cm,-3.81cm) {$d_{15}^{-}$};
 \node[anchor=west,text=blue!55!black] at (4.03cm,.48cm) {$H$};
\end{tikzpicture}

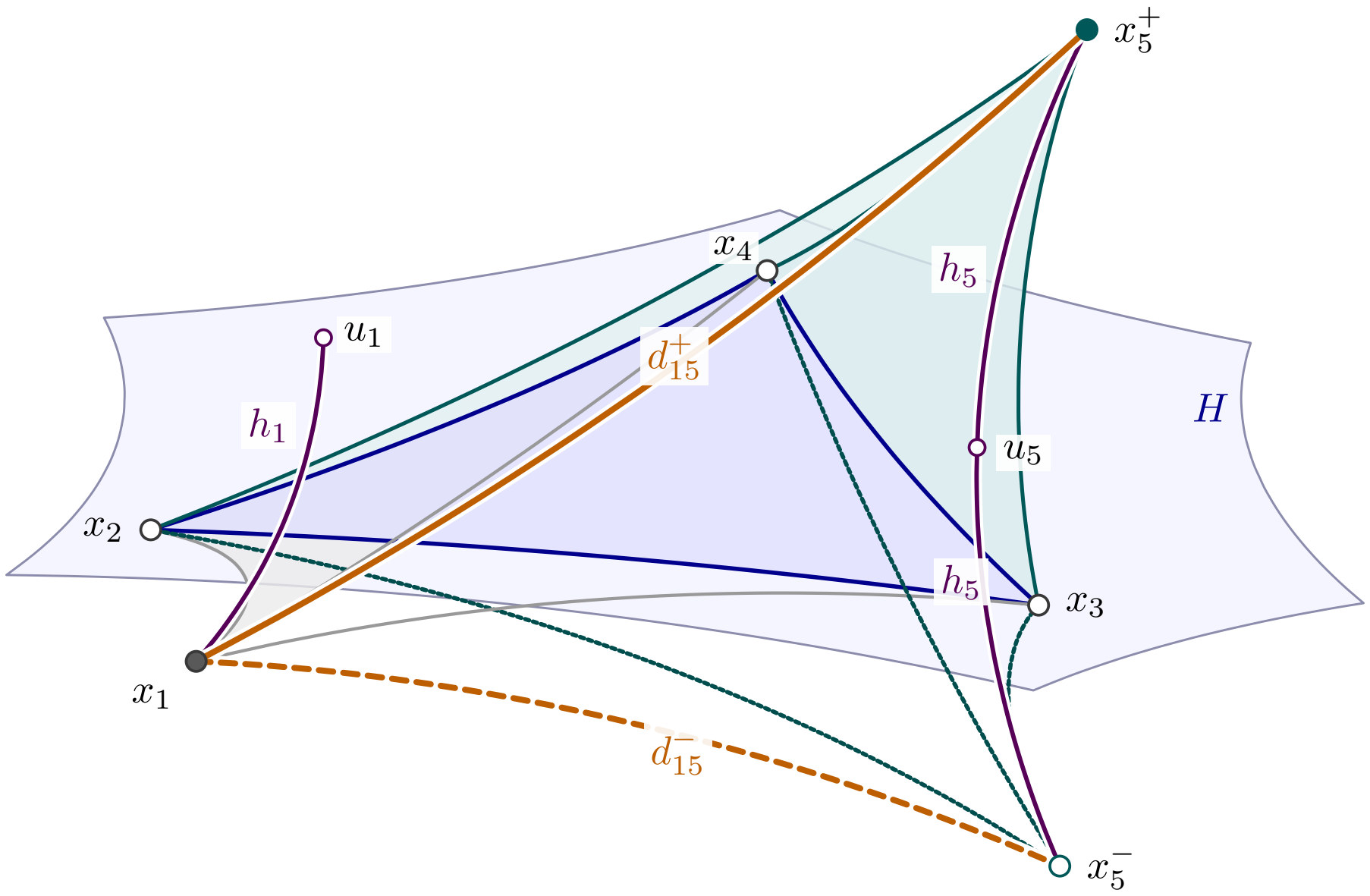
\captionof{figure}{Anchor geometry for Figure~\ref{fig:lego}(d), read as
complex two-channel models with $S=\{2,3,4\}$ and $T=\{1,5\}$. The plane
$H$ is the common anchor hyperplane; in an anchor frame the candidates
$x_5^{\pm}$ are complex conjugate covariances. The violet perpendiculars
end at the shapes $u_1,u_5$ of the information projections and have
lengths $h_v$ with $\cosh h_v=\sqrt{q_v}$; both candidates have the same
foot and the same loss $\frac c2\log q_5$. The orange geodesics are the
candidate distances, $\cosh d_{15}^{\pm}=\beta_{15}\pm\tau_{15}$, with
$x_5^-$ on the side of $x_1$; observing $D_{15}$ selects the placement.}
\label{fig:anchor-comparison}
\end{minipage}
\par\addvspace{2pt}

\begin{utheorem}[Anchor frames, information projection, and missing comparisons]
\label{thm:app-anchor-geometry}
Let $\Sigma_v=\rho_vA_{\F}(x_v)\in\Po_2(\F)$, $v=1,\ldots,N$, with $N\geq n+1$. Fix an anchor set $S$ with $|S|=n$ and a nonempty set $T$ of labels outside $S$. Write $k_{uv}=\ip{x_u}{x_v}$, assume that $C_S=(k_{ab})_{a,b\in S}$ has signature $(1,n-1)$, and for $v\in T$ put
\[
 b_v=(k_{av})_{a\in S},\qquad
 \alpha_v=C_S^{-1}b_v,\qquad
 q_v=b_v^t\alpha_v,\qquad
 p_v=\sum_{a\in S}\alpha_{v,a}x_a,\qquad u_v=q_v^{-1/2}p_v .
\]
Let $W=\Span\{x_a:a\in S\}$, $H=W\cap\Lob(\R^n)$ and $h_v=\dist(x_v,H)$. Then $q_v=\cosh^2h_v\geq1$, and the following hold.
\begin{enumerate}[(1)]
\item \emph{(Anchor coordinates and reflections.)}
There is $B\in\F^{2\times2}$ with $|\det B|=1$ such that all anchor covariances $B\Sigma_aB^*$, $a\in S$, are diagonal over $\R$ and real symmetric over $\C$. In any such frame write $\Sigma_v'=B\Sigma_vB^*=\bigl(s^{(v)}_{ab}\bigr)$. Then
\[
 q_v=\frac1{1-\varrho_v^2},\quad
 \varrho_v=\frac{s_{12}^{(v)}}{\sqrt{s_{11}^{(v)}s_{22}^{(v)}}}\quad(\F=\R),
 \qquad
 q_v=1+\frac{(\operatorname{Im}s_{12}^{(v)})^2}{\rho_v^2}\quad(\F=\C).
\]
Here $\varrho_v$ is the correlation coefficient of the two transformed channels. When $q_v>1$ the two placements of $x_v$ correspond to the two signs of $\varrho_v$, respectively of $\operatorname{Im}s_{12}^{(v)}$. The reflection in $H$ acts on covariances by $\Sigma'\mapsto E\Sigma'E$, $E=\diag(1,-1)$, over $\R$, and by $\Sigma'\mapsto\overline{\Sigma'}$ over $\C$.

\item \emph{(Information projection onto the anchor span.)}
Let $\mathcal S=\Po_2(\F)\cap\{\sum_{a\in S}t_a\Sigma_a:t_a\in\R\}$, and for $v\in T$ put
\begin{equation}\label{eq:app-projection-minimizer}
 \Sigma_v^\sharp=\sum_{a\in S}\alpha_{v,a}\frac{\rho_v}{\rho_a}\Sigma_a=\rho_vA_\F(p_v).
\end{equation}
Then $\Sigma_v^\sharp\in\mathcal S$, and
\begin{equation}\label{eq:app-projection}
 \min_{\Sigma\in\mathcal S}\KL(P_{\Sigma_v}\Vert P_\Sigma)
 =\min_{\Sigma\in\mathcal S}\KL(P_\Sigma\Vert P_{\Sigma_v})
 =\frac c2\log q_v=c\log\cosh h_v,
\end{equation}
attained uniquely at $\Sigma_v^\sharp$ and at $q_v^{-1}\Sigma_v^\sharp$, respectively. With the competitor restricted to the determinant of $\Sigma_v$, the minimum of $\KL(P_{\Sigma_v}\Vert P_\Sigma)$ is $c(\sqrt{q_v}-1)$, attained uniquely at $q_v^{-1/2}\Sigma_v^\sharp$. All three minimizers have the shape $u_v$. In the frame of (1), $B\Sigma_v^\sharp B^*$ is the diagonal part of $\Sigma_v'$ over $\R$ and its real part over $\C$.

\item \emph{(Missing comparisons and the required dimension.)}
Let $i\neq j$ in $T$ with $q_i,q_j>1$, and set
 
\begin{equation}\label{eq:app-beta-tau}
 \beta_{ij}=b_i^tC_S^{-1}b_j=\cosh h_i\cosh h_j\cosh\ell_{ij},\qquad
 \tau_{ij}=\sqrt{(q_i-1)(q_j-1)}=\sinh h_i\sinh h_j,
\end{equation}
where $\ell_{ij}=\dist(u_i,u_j)$ is the distance between the shapes of the two projections.
 
In $\Lob(\R^n)$ the entry $k_{ij}$ takes exactly two values compatible with the anchor data,
\begin{equation}\label{eq:app-two-values}
 k_{ij}=\cosh h_i\cosh h_j\cosh\ell_{ij}\mp\sinh h_i\sinh h_j ,
\end{equation}
the upper sign when $x_i,x_j$ lie on the same side of $H$ and the lower when they lie on opposite sides; both occur. For a trial value $k$ let
\[
 M(k)=\begin{pmatrix}
 C_S&b_i&b_j\\
 b_i^t&1&k\\
 b_j^t&k&1
 \end{pmatrix}.
\]
Its numbers of positive, negative and zero eigenvalues are
\begin{equation}\label{eq:app-anchor-inertia}
 \operatorname{In}M(k)=
 \begin{cases}
 (1,n,1),&|k-\beta_{ij}|=\tau_{ij},\\
 (1,n+1,0),&|k-\beta_{ij}|<\tau_{ij},\\
 (2,n,0),&|k-\beta_{ij}|>\tau_{ij}.
 \end{cases}
\end{equation}
Thus the anchor data together with $k_{ij}=k$ are realizable in dimension $n$ at the endpoints of $[\beta_{ij}-\tau_{ij},\beta_{ij}+\tau_{ij}]$, in dimension $n+1$ but not $n$ strictly inside, and in no hyperbolic dimension outside.
\end{enumerate}
\end{utheorem}

\begin{proof}
As in the proof of Theorem~\ref{thm:general-existence}, the anchors are linearly independent. Choose $\nu\in W^\perp$ with $\ip{\nu}{\nu}=-1$. Since $\ip{x_a}{p_v}=(b_v)_a=\ip{x_a}{x_v}$ for $a\in S$,
\begin{equation}\label{eq:app-common-anchor-placement}
 x_v=p_v+t_v\nu,\qquad \ip{p_v}{p_v}=q_v,\qquad t_v^2=q_v-1,
\end{equation}
and $q_v=\cosh^2h_v$ with nearest point $u_v$ by Theorem~\ref{thm:anchor-distance}.

(1) Choose two anchors. The change $Z\mapsto\Sigma_{a_1}^{-1/2}Z$ makes the first covariance $I_2$; an orthogonal or unitary change then diagonalizes the second. Over $\C$, a diagonal unitary $\diag(1,e^{\mathrm i\theta})$ fixes both and makes the off-diagonal entry of the third anchor real. Normalizing the determinant of the composite gives $B$. Now let $B$ be any such frame and $x_v'=L_Bx_v$, with $L_B$ the Lorentz isometry of Proposition~\ref{prop:app-pair-normal-form}(1), so that $\Sigma_v'=\rho_vA_\F(x_v')$. By \eqref{eq:app-covariance-map} the transformed anchors satisfy $(x_a')_2=0$ over $\R$ and $(x_a')_3=0$ over $\C$; being independent, they span this coordinate hyperplane, whose Lorentz-unit normal is the last basis vector $e_n$. Applying $L_B$ to \eqref{eq:app-common-anchor-placement} gives $t_v=\pm(x_v')_n$, and the off-diagonal entry of $\Sigma_v'$ is $\rho_v(x_v')_2$ over $\R$ and has imaginary part $\rho_v(x_v')_3$ over $\C$. Hence $q_v-1=(s_{12}^{(v)}/\rho_v)^2$, respectively $(\operatorname{Im}s_{12}^{(v)}/\rho_v)^2$, and over $\R$, $q_v=s_{11}^{(v)}s_{22}^{(v)}/\rho_v^2=(1-\varrho_v^2)^{-1}$. The reflection reverses the last coordinate and fixes the others, which is the stated action.

(2) By Proposition~\ref{prop:app-dictionary}(1), $\mathcal S=\{\rho A_\F(y):\rho>0,\ y\in H\}$. For a competitor $\Sigma=\rho A_\F(y)$ put $r=\rho_v/\rho$ and $k=\ip{x_v}{y}$, so that
\[
 \KL(P_{\Sigma_v}\Vert P_\Sigma)=c(rk-1-\log r),\qquad
 \KL(P_\Sigma\Vert P_{\Sigma_v})=c(r^{-1}k-1+\log r).
\]
By \eqref{eq:anchor-distance-ineq}, $k\geq\sqrt{q_v}$ on $H$ with equality only at $y=u_v$, and both divergences increase with $k$. The function $f(r)=r\sqrt{q_v}-1-\log r$ is strictly convex with minimum $\frac12\log q_v$ at $r=q_v^{-1/2}$, and the reverse divergence is $cf(r^{-1})$. The minimizers are therefore $\rho_v\sqrt{q_v}A_\F(u_v)=\Sigma_v^\sharp$ and $q_v^{-1}\Sigma_v^\sharp$; at fixed determinant $r=1$, with value $c(\sqrt{q_v}-1)$ at $\rho_vA_\F(u_v)$. In the frame of (1), $p_v'$ is obtained from $x_v'$ by setting the normal coordinate to zero.

(3) We have $\beta_{ij}=\ip{p_i}{p_j}=\sqrt{q_iq_j}\,\ip{u_i}{u_j}$, which is \eqref{eq:app-beta-tau}. Suppose the anchor data and a value $k$ are realized in some $\Lob(\R^d)$, and write $x_v=p_v+z_v$ with $z_v$ orthogonal to the anchor span and $-\ip{z_v}{z_v}=q_v-1$ for $v=i,j$. If $\theta$ is the angle between $z_i,z_j$ for the inner product $-\ip{\cdot}{\cdot}$, then
\begin{equation}\label{eq:app-angle}
 k=\ip{p_i}{p_j}+\ip{z_i}{z_j}=\beta_{ij}-\tau_{ij}\cos\theta .
\end{equation}
For $d=n$ the normal space is a line, $\cos\theta=\pm1$, and both signs occur because each model can be reflected independently. The Schur complement of $C_S$ in $M(k)$ is
\[
 Z(k)=\begin{pmatrix}
 1-q_i&k-\beta_{ij}\\
 k-\beta_{ij}&1-q_j
 \end{pmatrix},\qquad
 \det Z(k)=\tau_{ij}^2-(k-\beta_{ij})^2,
\]
with negative diagonal; adding its inertia to that of $C_S$ gives \eqref{eq:app-anchor-inertia}. The lower endpoint is at least $1$, being realized, so all entries of $M(k)$ are at least $1$ on the closed interval, and \cite[Theorem~A]{PV} gives the least realizing dimension.
\end{proof}

Formula \eqref{eq:app-two-values} is the classical expression for the distance between two points at heights $h_i,h_j$ over a hyperplane. Statistically it says that a missing comparison between two models with common anchors is determined by three quantities already available, namely the two outlier scores of Remark~\ref{rem:app-outlier}(1) and the comparison of the two projections, together with one sign.

\begin{remark}[Interpretations]
\label{rem:app-outlier}
Let $\omega_v=\frac c2\log q_v=c\log\cosh h_v$.
\begin{enumerate}[(1)]
\item \emph{Outlier score and likelihood.} The family $\mathcal S$ is a covariance model with linear structure in the sense of \cite{Anderson1973}. With $\mathcal L_v(\Sigma)=\operatorname E_{P_{\Sigma_v}}\log p_\Sigma(Z)$ the expected log-likelihood, part (2) gives $\omega_v=\mathcal L_v(\Sigma_v)-\max_{\Sigma\in\mathcal S}\mathcal L_v(\Sigma)$: the expected log-likelihood lost per observation by imposing the anchor structure. It is computed from the comparisons of $v$ with its anchors, the comparisons among the anchors, and the entropies, without any covariance matrix; it vanishes exactly when $\Sigma_v\in\mathcal S$, and it depends on the chosen anchor clique. By Remark~\ref{rem:fisher}, $h_v$ is, up to the factor $\sqrt c$, the Fisher--Rao distance from the shape of model $v$ to the anchor family.
\item \emph{Correlation, mutual information and phase.} Over $\R$, in the frame of (1) the anchors have uncorrelated, hence independent, channels, $\mathcal S$ is the family of positive diagonal covariances, and
\[
 \omega_v=-\tfrac12\log(1-\varrho_v^2)=I(Y_1;Y_2)
\]
is the mutual information between the two channels of $Y=BZ$ under model $v$. The anchor comparisons determine $|\varrho_v|$ and the branch records its sign. Over $\C$, the anchor cross-covariances $\operatorname E(Y_1\overline{Y_2})$ are real, the reflection conjugates $s_{12}^{(v)}$, and the branch records the sign of its imaginary part. Conjugation of observations is antilinear; for nondegenerate anchors and $q_v>1$ it is not induced by any complex-linear change of channels fixing the three anchors, since such a change is a scalar phase. A partial reflection $g_i$ applies the same sign change or conjugation to every model of the branch $D_i$.
\item \emph{A parity check.} For two models with common anchors the two local values of the comparison are $D_{ij}^{\pm}=c\bigl(r_{ij}(\beta_{ij}\pm\tau_{ij})-1-\log r_{ij}\bigr)$, with gap $2c\,r_{ij}\tau_{ij}$. With exact anchor data, a measurement of $D_{ij}$ with error less than $c\,r_{ij}\tau_{ij}$ decides between them. Since $k_{ij}=\beta_{ij}-\varepsilon_i\varepsilon_j\tau_{ij}$ in terms of the signs of \eqref{eq:app-common-anchor-placement}, such a measurement is a parity check on two binary signs.
\item \emph{Relaxing the dimension changes the model.} Values strictly between $D_{ij}^-$ and $D_{ij}^+$ keep the single positive eigenvalue but violate the rank bound. For real models they are realized by complex Hermitian shapes: after diagonalizing the two real anchors, \eqref{eq:app-angle} holds with $\theta$ the difference of the phases of the two cross-covariances.
 
For complex models they require $\Lob(\R^4)$ and correspond to no complex two-channel model; they are Lorentz--Gram entries of quaternionic Hermitian shapes, since the $2\times2$ quaternionic Hermitian matrices of determinant one form $\Lob(\R^5)$. The midpoint $\beta_{ij}$ of the interval is the average of the missing entry over the unobserved relative phase (Proposition~\ref{prop:mean-value}).
 
\end{enumerate}
\end{remark}

\begin{example}[Four real models, III]
\label{ex:four-models-3}
In Example~\ref{ex:four-models} the anchors are already diagonal, $\varrho_3^2=\tfrac12=1-q_3^{-1}$ and $\varrho_4^2=\tfrac45=1-q_4^{-1}$. The outlier scores are $\omega_3=\tfrac12\log2$ and $\omega_4=\tfrac12\log5$, the projections \eqref{eq:app-projection-minimizer} are $\Sigma_3^\sharp=\diag(2,1)$ and $\Sigma_4^\sharp=\diag(5,1)$, and
\[
 \beta_{34}=b_3^t\alpha_4=\tfrac72=\sqrt2\cdot\sqrt5\cdot\cosh\ell_{34},\qquad
 \cosh\ell_{34}=\tfrac{7}{2\sqrt{10}},\qquad \tau_{34}=1\cdot2 ,
\]
in agreement with $k_{34}=\tfrac72\mp2$. An intermediate reported value is informative as well: $k_{34}=\tfrac72$ passes the inertia test \eqref{eq:app-anchor-inertia} in dimension three but is excluded for real models, and it is the Lorentz--Gram entry obtained by replacing $\Sigma_4$ with the Hermitian matrix
$\left(\begin{smallmatrix}5&2\mathrm i\\-2\mathrm i&1\end{smallmatrix}\right)$, whose cross-covariance is in quadrature with that of $\Sigma_3$.
\end{example}

\begin{remark}[Other Gaussian families]
\label{rem:other-families}
\begin{enumerate}[(1)]
\item \emph{More channels.} For $p\geq3$ channels the shapes form the symmetric space $\mathrm{SL}_p/\mathrm{SO}_p$ of rank $p-1$, and $\tr(\Sigma_j^{-1}\Sigma_i)$ is not a function of a single invariant distance. The restriction to two channels is therefore structural: it is the case of rank one.
\item \emph{Isotropic location--scale families.} For $P_v=N(\mu_v,\sigma_v^2I_p)$ on $\R^p$ the Fisher metric is $2p\,(|du|^2+d\sigma^2)/\sigma^2$ with $u=\mu/\sqrt{2p}$, the metric of the upper half-space model of $\Lob(\R^{p+1})$ up to the factor $2p$, and with $k_{ij}$ the Lorentz--Gram entry and $r_{ij}=\sigma_i/\sigma_j$,
\[
 \KL(P_i\Vert P_j)=p\bigl(2r_{ij}k_{ij}-\tfrac12r_{ij}^2-\tfrac32-\log r_{ij}\bigr).
\]
Here, however, the entropy $\frac p2\log(2\pi e)+p\log\sigma_v$ is not independent of the hyperbolic point: it is its height, $\sigma_v^{-1}=\ip{x_v}{\ell}$ for a fixed null vector $\ell$. Prescribing the entropies therefore adds to the configuration an ideal point with all its ``distances'' known, which serves as a common anchor, and the completion problem becomes the Euclidean problem of Section~\ref{sec:euclid} for the means: with known $\sigma$'s each comparison is equivalent to the Euclidean distance $|\mu_i-\mu_j|$, and a new mean in $\R^p$ is attached to $p$ earlier ones. In this sense Euclidean Branch-and-Prune is the horospherical case of the hyperbolic one, and the two-channel covariance models, in which scale and shape are independent (Remark~\ref{rem:fisher}), are the genuinely hyperbolic statistical instance.
\end{enumerate}
\end{remark}

\section{Invariant kernels: two-point homogeneity, Gegenbauer and Bhattacharyya}
\label{sec:harmonic}

The arguments above use only elementary Lorentz geometry, but the ambient space belongs to a rich harmonic-analytic framework \cite{HelgasonGGA2000,Terras2013,Wolf2007}, which explains why every pair formula of Section~\ref{sec:applications} is a function of one distance, and which singles out two kernels: the Lorentz--Gram kernel itself and the Bhattacharyya affinity.

\subsection{Radial kernels}

Fix the base point $o=e_0$ and write $G=\mathrm{SO}_0(1,n)$, $K=\mathrm{SO}(n)$, so that $\Lob(\R^n)\simeq G/K$. Real hyperbolic space is two-point homogeneous: if $\dist(x,y)=\dist(x',y')$, an isometry carries $(x,y)$ to $(x',y')$, because $K$ is transitive on geodesic spheres about $o$. Hence every $G$-invariant kernel is radial, $\kappa(x,y)=f(\dist(x,y))$. Proposition~\ref{prop:app-pair-normal-form}(2) is the concrete form of this principle for the action of $\mathrm{SL}_2(\F)$ on covariance shapes: at fixed entropies every invariant pair statistic is a radial kernel on $\Lob(\R^2)$ or $\Lob(\R^3)$.

The pair $(G,K)$ is a Gelfand pair: the convolution algebra of $K$-bi-invariant integrable functions on $G$ is commutative, and its characters are given by the elementary spherical functions. The spherical function $\varphi_\lambda$ is the radial solution of
\begin{equation}\label{eq:spherical-radial-ode}
 \varphi_\lambda''(r)+(n-1)\coth r\,\varphi_\lambda'(r)
   =-\bigl(\lambda^2+\tfrac{(n-1)^2}4\bigr)\varphi_\lambda(r),
 \qquad
 \varphi_\lambda(0)=1 .
\end{equation}
For real $\lambda$ these functions are positive definite: $\bigl[\varphi_\lambda(\dist(x_i,x_j))\bigr]_{i,j}$ is positive semidefinite for every finite configuration. By the Bochner--Godement theorem, the continuous positive definite radial functions are exactly the integrals of positive definite spherical functions against positive measures \cite{HelgasonGGA2000,Wolf2007}.

There is also a polynomial family, closer to the algebra used here. Bannai, Blokhuis, Seidel and Delsarte \cite{BannaiBlokhuisSeidelDelsarte1984} obtained an addition formula on the hyperboloid for the zonal kernels
\begin{equation}\label{eq:hyperbolic-zonal-polynomials}
        \Phi_k(r)
        =\frac{C_k^{(n-1)/2}(\cosh r)}{C_k^{(n-1)/2}(1)},
        \qquad k=0,1,2,\ldots,
\end{equation}
where $C_k^{(n-1)/2}$ is the Gegenbauer polynomial; because the invariant form on Lorentz-harmonic polynomials is indefinite, the formula is a signed sum of squares. These kernels satisfy $\Phi_k''+(n-1)\coth r\,\Phi_k'=k(k+n-1)\Phi_k$, so that $\Phi_k=\varphi_{\mathrm i(k+(n-1)/2)}$: they are nonunitary values of the spherical family at which finite-dimensional representations appear. Since $\Phi_1(r)=\cosh r$, the Lorentz--Gram matrix is the first nonconstant member $\bigl[\Phi_1(\dist(x_i,x_j))\bigr]$ of this hierarchy, and its single positive eigenvalue is the signature of the addition formula in degree one. For fully specified data the higher matrices $\bigl[\Phi_k(\dist(x_i,x_j))\bigr]$ carry no independent realizability information, being entrywise polynomials of the first; they are relevant for structured configurations such as the few-distance sets of \cite{NeumaierSeidel1983,BannaiBlokhuisSeidelDelsarte1984}. A common isometry preserves every radial kernel entry, whereas a partial reflection changes the entries at unspecified pairs between a branch and its complement; this is why additional radial measurements prune the realization orbit.

\subsection{The Bhattacharyya kernel and the Wallach set}

Unlike the Lorentz--Gram kernel, the Bhattacharyya affinity of Theorem~\ref{thm:app-statistical-consequences}(3) is positive definite.

\begin{proposition}[The Bhattacharyya kernel]
\label{prop:bc-kernel}
Let $(n,c)=(2,1)$ or $(3,2)$.
\begin{enumerate}[(1)]
\item For every family $\Sigma_i=\rho_iA_\F(x_i)\in\Po_2(\F)$ the matrix $[\mathrm{BC}_{ij}]$ is positive semidefinite with unit diagonal. In terms of $y_i=\rho_ix_i$ and $\Delta(y)=\ip{y}{y}$,
\begin{equation}\label{eq:bc-cone}
 \mathrm{BC}_{ij}=\Delta(y_i)^{c/4}\,\Delta(y_j)^{c/4}\,
 \Delta\Bigl(\frac{y_i+y_j}2\Bigr)^{-c/2}.
\end{equation}
\item Consequently $r\mapsto\cosh^{-c}(r/2)$ is a positive definite radial function on $\Lob(\R^n)$: for all $x_1,\ldots,x_N\in\Lob(\R^n)$ the matrix $\bigl[\cosh^{-c}(\dist(x_i,x_j)/2)\bigr]$ is positive semidefinite. For $n=3$, where $\varphi_\lambda(r)=\sin(\lambda r)/(\lambda\sinh r)$, its spherical expansion is explicit:
\begin{equation}\label{eq:bc-spherical}
 \cosh^{-2}\frac r2=\int_0^\infty\frac{4\lambda}{\sinh\pi\lambda}\,\varphi_\lambda(r)\,d\lambda .
\end{equation}
\end{enumerate}
\end{proposition}

\begin{proof}
(1) $\mathrm{BC}_{ij}$ is the inner product of $\sqrt{p_{\Sigma_i}}$ and $\sqrt{p_{\Sigma_j}}$ in $L^2(\F^2)$. Since $A_\F$ is linear, $\det\frac12(\Sigma_i+\Sigma_j)=\Delta\bigl(\frac12(y_i+y_j)\bigr)=\frac14(\rho_i^2+\rho_j^2+2\rho_i\rho_jk_{ij})$ and $\det\Sigma_i=\Delta(y_i)$, so \eqref{eq:bc-cone} is the second formula in \eqref{eq:app-chernoff}.
(2) Take all scales equal in (1). For $n=3$, the classical integral $\int_0^\infty\frac{\sin\lambda r}{\sinh\pi\lambda}\,d\lambda=\frac12\tanh\frac r2$ gives
$\int_0^\infty\frac{4\lambda}{\sinh\pi\lambda}\frac{\sin\lambda r}{\lambda\sinh r}\,d\lambda=\frac{2\tanh(r/2)}{\sinh r}=\cosh^{-2}\frac r2$.
\end{proof}

\begin{remark}[The Gaussian exponent is a Wallach point]
\label{rem:wallach}
The vectors $y=\rho x$ fill the Lorentz cone $\Omega=\{y:\ip{y}{y}>0,\ y_0>0\}\subset\R^{n+1}$, the symmetric cone of a Jordan algebra of rank two with Peirce constant $n-1$ and determinant $\Delta$. By Gindikin's theorem \cite[Chapter~VII]{FarautKoranyi1994}, $\Delta^{-s}$ is the Laplace transform of a positive measure on $\overline\Omega$ exactly for $s$ in the Wallach set $\{0\}\cup[\frac{n-1}2,\infty)$; for such $s$ the kernel $(y,y')\mapsto\Delta(y+y')^{-s}$ is positive definite on $\Omega$. The exponent $s=c/2$ in \eqref{eq:bc-cone} is $\frac{n-1}2$ in both fields: the Gaussian affinity sits at the first point of the continuous part. The corresponding measure is carried by the boundary of the cone, and this is the Gaussian integral itself: $\int_{\F^2}e^{-z^*\Sigma z}\,dz$ is proportional to $(\det\Sigma)^{-c/2}$ and is the Laplace transform of the image of Lebesgue measure under $z\mapsto zz^*$, which is carried by the matrices of rank one.

Positivity of $[\mathrm{BC}_{ij}]$, computed from the entries $k_{ij}$ and the entropies by \eqref{eq:app-chernoff}, is thus a necessary condition for a completed array which involves the dimension through an exponent rather than through a rank. We do not know how much of the rank condition it captures. In Example~\ref{ex:four-models} it holds for every $k_{34}$ in $[\tfrac32,\tfrac{11}2]$, so it does not by itself exclude the complex completions there.
\end{remark}

\subsection{Averaging over the stabilizer of the anchors}

The interval of Theorem~\ref{thm:app-anchor-geometry}(3) has a canonical probability measure, and its midpoint is a mean value.

\begin{proposition}[Mean value of a missing entry]
\label{prop:mean-value}
In the setting of Theorem~\ref{thm:app-anchor-geometry}(3), realize the anchors and the points $x_i,x_j$ in a hyperbolic space in which the Lorentz-orthogonal complement $\mathcal N$ of the anchor span has dimension $s\geq2$. The group $\mathrm O(\mathcal N)\cong\mathrm O(s)$ of isometries fixing the anchor span pointwise preserves the anchor data of each point. If $g$ is distributed according to its Haar probability measure, then $k_{ij}(g)=\ip{x_i}{gx_j}$ equals $\beta_{ij}-\tau_{ij}t$, where $t\in[-1,1]$ has density proportional to $(1-t^2)^{(s-3)/2}$, and
\[
 \operatorname E\,k_{ij}(g)=\beta_{ij},\qquad
 \operatorname{Var}k_{ij}(g)=\frac{\tau_{ij}^2}{s}.
\]
For $s=2$, the case of real two-channel models regarded as complex ones, $k_{ij}=\beta_{ij}-\tau_{ij}\cos\theta$ with $\theta$ uniform: $\beta_{ij}$ is the missing entry averaged over an unobserved relative phase of the two cross-covariances.
\end{proposition}

\begin{proof}
By \eqref{eq:app-angle}, $k_{ij}(g)=\beta_{ij}-\tau_{ij}\cos\theta(g)$, where $\theta(g)$ is the angle between $z_i$ and $gz_j$ in the Euclidean space $(\mathcal N,-\ip{\cdot}{\cdot})$. The direction of $gz_j$ is uniform on the unit sphere of $\mathcal N$, so $\cos\theta(g)$ is distributed as a coordinate of a uniform point of $S^{s-1}$: it has the stated density, mean zero and variance $1/s$.
\end{proof}

\section{Tree-like data and Gromov products}
\label{sec:trees}

This section is independent of the statistical setting: we use only Theorem~\ref{thm:anchor-distance}, in dimension $n=2$. Hyperbolic space is a standard target for embeddings of hierarchical data and of complex networks
\cite{Sarkar2011,KrioukovPapadopoulosKitsakVahdatBoguna2010,NickelKiela2017,NickelKiela2018,SalaDeSaGuRe2018,GaneaBecigneulHofmann2018,ChamiYingReLeskovec2019},
and hyperbolic distance matrices have been studied by semidefinite methods in \cite{TabaghiDokmanic2020}. We record what the present exact construction contributes in this direction, and where it stops.

For points $a,b,x$ of a metric space, the Gromov product is
$(a|b)_x=\tfrac12\bigl(d(x,a)+d(x,b)-d(a,b)\bigr)$.
In a tree metric it is the distance from $x$ to the path joining $a$ and $b$. For $n=2$ an anchor set is a pair $\{a,b\}$ and the anchor hyperplane is the hyperbolic line through $x_a$ and $x_b$.

\begin{lemma}\label{lem:log2}
If $h,s\geq0$ and $\cosh d=\cosh h\cosh s$ with $d\geq0$, then $h+s-\log2\leq d\leq h+s$.
\end{lemma}

\begin{proof}
The upper bound holds because $\cosh h\cosh s\leq\cosh(h+s)$. For the lower bound we may assume $h+s\geq\log2$. Then
\[
 \cosh h\cosh s-\cosh(h+s-\log2)
 =\tfrac12\cosh(h-s)-\tfrac34e^{-(h+s)}\geq\tfrac12-\tfrac38>0 .\qedhere
\]
\end{proof}

\begin{proposition}[The local test and the Gromov product]
\label{prop:app-gromov}
Let $n=2$, let $x_a\neq x_b$ and $x$ be points of $\Lob(\R^2)$ with
mutual distances $d_{ab},d_{xa},d_{xb}$, and let $q=b^tC^{-1}b$ be
formed as in Theorem~\ref{thm:general-sphere-intersection}, so that
$h=\arsinh\sqrt{q-1}$ is the distance from $x$ to the line
through $x_a$ and $x_b$. The nearest point of this line lies on the
segment between $x_a$ and $x_b$ if and only if $C^{-1}b\geq0$
entrywise, that is, if and only if
\begin{equation}\label{eq:app-foot-condition}
 \cosh d_{ab}\cosh d_{xb}\geq\cosh d_{xa}
 \quad\text{and}\quad
 \cosh d_{ab}\cosh d_{xa}\geq\cosh d_{xb}.
\end{equation}
In this case
\begin{equation}\label{eq:app-gromov}
 (a|b)_x\leq h\leq(a|b)_x+\log2 ,
\end{equation}
and the constant $\log2$ cannot be improved.
\end{proposition}

\begin{proof}
Write $\kappa=\cosh d_{ab}>1$ and
$b=(\beta_a,\beta_b)=(\cosh d_{xa},\cosh d_{xb})$. Then
\[
 C^{-1}b=\frac1{\kappa^2-1}
   \begin{pmatrix}\kappa\beta_b-\beta_a\\ \kappa\beta_a-\beta_b\end{pmatrix},
\]
so $C^{-1}b\geq0$ is \eqref{eq:app-foot-condition}. By
Theorem~\ref{thm:anchor-distance} the nearest point $u$ is a
nonnegative combination of $x_a,x_b$ exactly in this case, and the
points of the line with this property form the segment. Assume this,
and put $s=\dist(u,x_a)$, $t=\dist(u,x_b)$, so that $s+t=d_{ab}$. The
same theorem gives $\ip{x}{x_a}=\sqrt q\,\ip{u}{x_a}$, that is,
\[
 \cosh d_{xa}=\cosh h\cosh s,\qquad \cosh d_{xb}=\cosh h\cosh t .
\]
By Lemma~\ref{lem:log2}, $h+s-\log2\leq d_{xa}\leq h+s$ and
$h+t-\log2\leq d_{xb}\leq h+t$. Adding and subtracting $d_{ab}=s+t$
gives $2h-2\log2\leq2(a|b)_x\leq2h$. As $h,s,t\to\infty$ we have
$\cosh d_{xa}\sim\frac14e^{h+s}$, so $d_{xa}-(h+s)\to-\log2$, likewise
for $d_{xb}$, and $h-(a|b)_x\to\log2$.
\end{proof}

\begin{remark}[Scaling limit, phylogenetic placement and limitations]
\label{rem:app-trees}
\begin{enumerate}[(1)]
\item \emph{Scaling limit.} Let $\delta$ be a tree metric on three
leaves $a,b,x$ with strict triangle inequalities, and for $\tau>0$
realize the triangle with sides $\tau\delta$ in $\Lob(\R^2)$. Let
$\mu>0$ be the smaller of $\delta_{ab}+\delta_{xb}-\delta_{xa}$ and
$\delta_{ab}+\delta_{xa}-\delta_{xb}$. If $\tau\mu\geq2\log2$, then
$\cosh(\tau\delta_{ab})\cosh(\tau\delta_{xb})\geq
\tfrac14e^{\tau(\delta_{ab}+\delta_{xb})}\geq e^{\tau\delta_{xa}}$, and
symmetrically, so \eqref{eq:app-foot-condition} holds and
\eqref{eq:app-gromov} yields
\[
 0\leq\frac{h_\tau}{\tau}-(a|b)_x^{\delta}\leq\frac{\log2}{\tau}.
\]
Thus $\tau^{-1}\arsinh\sqrt{q_\tau-1}$ recovers the length of the
pendant path from $x$ to the path between $a$ and $b$ within
$\log2/\tau$.
\item \emph{Placement.} An insertion step of
Theorem~\ref{thm:general-existence} is therefore a closed-form
analogue of distance-based placement of a query taxon in a reference
phylogeny: the distances to the anchors determine the attachment
height through $q_i$, the coefficients $\alpha_i$ locate the foot, and
one further distance resolves the reflection ambiguity. This may be
compared with the learned hyperbolic placement of
\cite{JiangTabaghiMirarab2022}; here no optimization is involved.
\item \emph{Hierarchical storage.} The construction tree of
Definition~\ref{def:construction-tree} is itself a hierarchy. The
skeleton distances together with one sign per strict vertex encode all
$N(N-1)/2$ distances of a realization. Inserting a leaf requires one
local solve and no global re-optimization, and a partial reflection
changes only distances between a branch and its complement.
\item \emph{Limitations.} These statements concern exact hyperbolic
data. A tree metric in which a branch point is itself one of the
labelled points is not realizable in any $\Lob(\R^n)$: three leaves at
distance $1$ from a labelled centre $o$, with mutual distances $2$,
would have $o$ as the midpoint of each pair, which forces three unit
tangent vectors at $o$ to be pairwise opposite. Leaf metrics alone may
be realizable, as the $N$ leaves of a star form a regular simplex in
$\Lob(\R^{N-1})$, but in general not in a prescribed low dimension.
Moreover, for $n\geq3$, anchors lying on a common path of a tree
satisfy a triangle equality; they are collinear and violate the anchor
nondegeneracy condition, and nearby data are ill conditioned. An
application to actual hierarchical or phylogenetic data therefore
requires a treatment of inexact distances, for instance an interval
version of the test $q_i\geq1$ in the spirit of
\cite{LavorLibertiMucherino2013}, together with a choice of anchors
away from common paths. We leave this for future work.
\end{enumerate}
\end{remark}

\subsection*{Acknowledgments}
Prateek Kumar Vishwakarma acknowledges support from the  Anusandhan National Research Foundation (ANRF) through the Ramanujan Fellowship (RJF/2026/000046).

\subsection*{AI acknowledgments} Fable 5.2 (Anthropic) was consulted for the statistical applications and organization of the text. The authors independently checked all suggestions incorporated into the paper and take responsibility for the final manuscript.

\end{document}